\documentclass[a4paper,12pt]{article}

\usepackage[a4paper, left=2.5cm, right=2.5cm, top=2.5cm, bottom=2.5cm]{geometry}
\usepackage[utf8]{inputenc}
\usepackage[T1]{fontenc}
\usepackage{amsmath, amssymb, amsthm}
\usepackage[numbers, sort&compress]{natbib}
\usepackage{subcaption}
\usepackage{authblk}
\usepackage[colorlinks=true, allcolors=blue]{hyperref}
\usepackage{booktabs}
\usepackage{graphicx}

\newtheorem{teo}{Theorem}
\newtheorem{defi}{Definition}

\newtheorem{obs}{Remark}

\newenvironment{pf}{\begin{proof}}{\end{proof}}

\DeclareMathOperator{\E}{E}
\DeclareMathOperator{\diag}{diag}
\DeclareMathOperator{\Var}{Var}

\title{\textbf{Optimal Reduced-Dimension Sequential Fusion Filtering of $\beta$-quaternion Signals under Fading Measurements, Mixed Attacks, and Correlated Noises}\thanks{This work was supported by the Research and Knowledge Transfer Plan 2025 of the University of Jaén (grant 2025/00345/001), and grant PRE2022-101413, funded by MCIN/AEI/10.13039/501100011033 and ESF+. This work is also part of the I+D+i project PID2025-172916NB-I00, funded by MICIU/AEI/10.13039/501100011033/ and ERDF/EU.}}

\author[1]{Felicidad Gutiérrez-Trujillo\thanks{Corresponding author. E-mail: \texttt{ftrujill@ujaen.es} \textbar{} ORCID: \href{https://orcid.org/0000-0000-6877-4625}{0009-0000-6877-4625}}}
\author[1]{José D. Jiménez-López\thanks{E-mail: \texttt{jdomingo@ujaen.es} \textbar{} ORCID: \href{https://orcid.org/0000-0003-1263-5508}{0000-0003-1263-5508}}}
\author[1]{Rosa M. Fernández-Alcalá\thanks{E-mail: \texttt{rmfernan@ujaen.es} \textbar{} ORCID: \href{https://orcid.org/0000-0002-3329-6624}{0000-0002-3329-6624}}}

\affil[1]{Department of Statistics and Operations Research, University of Jaén, Campus Las Lagunillas s/n, 23071 Jaén, Spain}

\date{}

\begin{document}

\maketitle

\begin{abstract}
This paper addresses the sequential fusion estimation problem for $\beta$-quaternion signals from fading measurements subject to mixed cyber-attacks and correlated noises. To alleviate the inherent computational burden, the problem is formulated directly within the $\beta$-quaternion algebra. Then, by exploiting first-order properness conditions, a dimension-reduced sequential fusion filtering (SFF) algorithm is developed, significantly decreasing the number of operations per iteration without any loss of accuracy. 
The proposed algorithm achieves superior computational efficiency compared to conventional real-valued domain approaches.
Furthermore, the equivalence between the SFF and centralized fusion filtering (CFF) estimators is rigorously proven, which ensures the optimality while substantially reducing the computational complexity. Numerical simulations are provided to demonstrate the performance, robustness, and computational advantages of the proposed algorithms compared to widely linear (WL) or real-valued processing. Finally, the superiority of the proposed $\beta$-quaternion algorithm over conventional quaternion processing is checked through a practical application scenario based on the motion equation.

\vspace{0.6em}
\end{abstract}

\maketitle

\section{Introduction}
In recent years, with the rapid development of electronic, communication, and networking technologies, multisensor fusion estimation has attracted increasing attention in numerous engineering fields, such as embedded navigation, robotics, signal processing, and networked systems, owing to its ability to provide more accurate and reliable information than single-sensor approaches, which are often limited  by noise, disturbances, or constrained observability  \cite{Zhang20266017, Jin20262935, s18020488}.
However, multisensor systems integrate data from multiple sources, often spatially distributed across different locations, improving estimation accuracy and robustness against sensor failures or degraded measurements.

Depending on how the sensor information is processed and combined, different estimation fusion strategies arise, namely centralized, distributed, and sequential schemes. 
In centralized fusion method, all sensor measurements are sent to a common processing unit, where the estimation is performed jointly \cite{Li2022}. This approach allows for optimal state estimates; however, it requires all data to be available before the process begins, which implies high dimensionality and a significant computational load.
Distributed fusion architecture, on the other hand, relies on each sensor generating local estimates based on its own measurements. These estimates are then transmitted to a fusion center, where they are combined to obtain a global distributed fusion filter \cite{Zhao202519888}. However, this strategy typically involves a slight loss of optimality compared to centralized fusion approach, since not all the information is used jointly. Alternatively, sequential fusion technique processes measurements as they arrive at the fusion center, updating the estimate successively \cite{s25216702, sym17060948, YAN2020154}. This approach can achieve performance comparable to centralized fusion under certain conditions \cite{8352729,MA2023101885,LIN2019128}. However, in the presence of factors such as correlated measurements, modeling inaccuracies, or information loss during the sequential updates, the sequential fusion filtering (SFF) estimator may become suboptimal \cite{YAN20133607}. Despite this limitation, it offers greater computational efficiency and does not require waiting for all data to be available, making it particularly suitable for real-time applications and environments with delays or asynchronous data arrival. 
In particular, the problem of sequentially fusing information from multiple sensors has become highly relevant in applications such as cyber-physical systems, autonomous vehicles, the industrial IoT, smart grids, and aerospace systems \cite{Geng2023488, Cao20261854}. In these environments, real-world operating conditions deviate significantly from the ideal assumptions made in classical estimation theory.

One of the main limitations of conventional models lies in assuming perfectly reliable measurements or those perturbed only by independent additive noise. However, in real-world applications, measurements can be affected by various sources of uncertainty associated with both the physical environment and the transmission channel, which can significantly degrade the quality of the available information.
Among these uncertainties, fading measurements stand out \cite{8352729}. They model the attenuation or random degradation of the measured signal using multiplicative factors. This phenomenon can originate from adverse environmental conditions (such as rain, wind, waves, or fluctuations typical of marine environments)  \cite{DAI2024105692}, as well as from interference, hardware limitations, or variations in the quality of the communication channel \cite{9380542}. As a result, the received information may arrive partially degraded, reducing its reliability for estimation. 
It should be noted that fading measurements constitute a general framework encompassing various degradation scenarios. Specifically, they include the total loss of information, known as missing measurements, in which the system only has noise or a signal mixed with noise \cite{Gu2026579}.

In addition to measurement degradations induced by physical phenomena and communication channels, modern systems are also subject to security-related threats. Specifically, in the context of cyber-physical systems, measurements can be the target of malicious attacks that compromise both the availability and integrity of the information \cite{Li20258224}. Among the most relevant threats are Denial-of-Service (DoS) attacks \cite{Liu2026, Yang2025}, which cause the loss or unavailability of measurements, and deception attacks \cite{8811595, 11223659}, in which an adversary introduces falsified data into the estimation process.
In many practical scenarios, attacks may occur either individually or in combination, giving rise to hybrid or mixed attack scenarios \cite{Tian2024, CABALLEROAGUILA2025, Bi202650, ZHANG2025168}. Under these scenarios, different sensors can be affected by different types of attacks, or a single sensor can experience different attacks at different times. This heterogeneity in the nature of the disturbances significantly increases the complexity of the estimation problem.
To mitigate the effects of DoS attacks, resilience strategies based on the use of alternative information, such as the latest available measurement or a predicted estimate derived from previous measurements, are commonly employed \cite{Yang2025,Tian2024, CABALLEROAGUILA2025, Bi202650}. However, deception attacks are particularly challenging to detect, since they involve injecting falsified information into the measurement process, affecting the reliability of the measurements.

Moreover, in practical systems, signal and measurement noises are often not statistically independent. They may exhibit temporal and cross-correlation due to shared disturbance sources, environmental influences, or coupling effects in the system dynamics \cite{sym17060948, Huang2025}.

Traditionally, these problems have been addressed within the real-valued framework. However, over the last two decades, there has been growing interest in using hypercomplex algebras for signal processing applications due to the computational benefits they offer. These algebras extend the classical complex numbers by introducing one real and three imaginary components, providing an efficient framework for representing multidimensional signals.
 Several hypercomplex algebras have been explored in the literature, including quaternions \cite{Zhou2023}, tessarines \cite{Cariow20257751}, dual quaternions \cite{Gao2026, Cai2026}, and octonions \cite{Li2023780}, among others, with applications in robotics, color image processing, signal processing, and neural networks. Among them, quaternions are the most widely used due to their well-known ability to represent rotations in the three-dimensional space.

In this context, $\beta$-quaternions have recently been introduced as a parametric extension of classical quaternions, where each value of the parameter $\beta\in\mathbb{R}-\{0\}$ defines a different algebraic structure \cite{Navarro2023}. This generalization can achieve improved performance compared to standard quaternion-based processing \cite{Jimenez2025}.
A key motivation for using hypercomplex algebras lies in their ability to develop more efficient estimation algorithms than real-valued formulations. When certain properness characteristics associated with second-order statistics are met, they allow for reduced-dimensional processing, yielding the same solution without loss of precision, which directly translates into a lower computational load. This is especially relevant in multisensor fusion problems, where computational efficiency is crucial.

In the domain of $\beta$-quaternions, the properness conditions has been defined in \cite{Navarro2023} as a generalization of the circularity concept, originally introduced for complex and quaternion signals and widely used in signal processing and neural network applications \cite{Xiang201972, Krupinski202472445, e23070856}. In general, the optimal processing of 4D hypercomplex signals is achieved through the widely linear (WL) processing, which operates on augmented vectors composed of the original signal and three additional auxiliary functions, resulting in a four-dimensional representation. 
However, when first-order properness conditions are satisfied, the solution obtained via the WL processing is identical to that of the strictly linear (SL) processing. Since the SL approach relies solely on the original signal, the dimensionality of the estimation problem is effectively reduced to one-quarter without any loss of accuracy. 
It is important to note that this solution is also equivalent to the one obtained through a real-valued formulation, but with significantly lower computational complexity. 
This computational saving stems from avoiding the need to operate with augmented vectors in each iteration. Consequently, this reduction in complexity makes hypercomplex frames, and in particular $\beta$-quaternion models, especially attractive for computationally demanding applications such as multisensor fusion estimation problems.

Motivated by the above considerations, this paper addresses, in a unified and more realistic framework, the sequential fusion estimation problem of multidimensional signals from measurements of multiple sensors, which are simultaneously affected by fading-type degradation, hybrid attacks (including DoS attacks and deception attacks) and noise structures exhibiting both autocorrelation and cross-correlations at the same and previous time instants. 
Most existing papers that address these estimation challenges are developed within real-valued frameworks \cite{YIN20221, s20226445, 9760103, 10891136}.
In contrast, the present research formulates the problem in the $\beta$-quaternion domain, enabling a unified treatment of multidimensional signals while exploiting structural properties that allow dimensionality reduction. This results in more efficient estimation algorithms without compromising performance, representing a key distinction from existing approaches.
This research primarily addresses the following challenges:
\begin{itemize}
\item Sequential fusion estimation developed within the $\beta$-quaternion algebra for multisensor systems with fading measurements and hybrid attacks.
\item Addressing sequential fusion estimation based on a state-space model where the white noises of both the signal and the measurements are autocorrelated and cross-correlated.
\item In the $\beta$-quaternion algebra, under properness conditions, a sequential algorithm with lower dimensionality than the real-world case is achieved without accuracy loss.
\item The dimensionality reduction results in substantial computational savings. 
\item Comparison between the accuracy of the SFF and centralized fusion filtering (CFF) estimators.
\end{itemize}
To this purpose, the paper is structured as follows: Section~II presents the mathematical notation and provides a brief overview of the $\beta$-quaternion algebra. Section~III delivers the problem statement, introduces the state-space model equations in the $\beta$-quaternion framework, and details their characteristics under first-order properness conditions. To establish a baseline for global optimality and facilitate the subsequent proof of equivalence, the CFF estimator is first derived under properness conditions in Section~IV. 
Section~V introduces the SFF algorithm, also developed under first-order properness conditions. Section~VI is dedicated to demonstrate the equivalence between the CFF and SFF estimators, thereby proving the optimality of the sequential approach. In Section~VII, numerical simulations are provided to validate the robustness, estimation performance, and computational advantages of the proposed SFF algorithm under various non-ideal scenarios, including a practical application example governed by the motion equation. Finally, Section~VIII summarizes the main conclusions of the paper.

\section{Conceptual Foundations}\label{section2}
This section introduces the notation used throughout the manuscript and briefly summarizes the $\beta$-quaternion algebra adopted in this study (see \cite{Navarro2023} for further details). All stochastic processes analyzed in this paper are assumed to have zero mean.

\subsection{Notation}
Scalar quantities are denoted using bold lowercase letters, while bold lowercase letters are used for column vectors. Matrices are represented by bold uppercase letters. The sets of real and natural numbers are denoted by $\mathbb{R}$ and $\mathbb{N}$, respectively.

The symbol $\mathbb{Q}_{\beta}$ denotes the $\beta$-quaternion field. An $n$-dimensional $\beta$-quaternion vector is written as $\mathbf{x} \in \mathbb{Q}_{\beta}^n$, whereas an $n \times m$ $\beta$-quaternion matrix is denoted by $\mathbf{A} \in \mathbb{Q}_{\beta}^{n \times m}$. Transpose and $\rho$-Hermitian transpose are indicated by $(\cdot)^{\texttt{T}}$ and $(\cdot)^{\texttt{H}_{\rho}}$, respectively. The operators $\E[\cdot]$, and $\Var(\cdot)$ denote expectation, and variance, respectively.

The operator $\diag(\cdot)$ is used to represent diagonal or block-diagonal matrices. The zero and the identity matrices of dimensions $n\times m$ and $n\times n$ are denoted by $\mathbf{0}_{n \times m}$ and $\mathbf{I}_n$, respectively, while $\mathbf{1}_n$ denotes the $n$-dimensional ones vector.

Finally, $\otimes$, and $\star$ denote the Kronecker, and element-wise product, respectively. The Kronecker delta is written as $\delta_{i,j}$, and $\mathcal{R}\{\cdot\}$ denotes the real part of its argument.

\subsection{$\beta$-quaternion Algebra: a Brief Review}
 In this framework, any $n$-dimensional $\beta$-quaternion random process $\mathbf{x}(t)\in\mathbb{Q}_{\beta}^n$ can be represented by one real and three imaginary parts as:
\begin{equation*}\label{señal}
    \mathbf{x}(t)=\mathbf{x}_r(t)+\iota\mathbf{x}_\iota(t)+\jmath\mathbf{x}_{\jmath}(t)+\kappa\mathbf{x}_{\kappa}(t), \quad t\in\mathbb{N},
\end{equation*}
where $\mathbf{x}_r(t), \mathbf{x}_\iota(t), \mathbf{x}_{\jmath}(t), \mathbf{x}_{\kappa}(t)\in\mathbb{R}^n$. The imaginary units $\{\iota,\jmath,\kappa\}$ are characterized by the multiplication constraints $\iota^2=-1$ and $\jmath^2=\kappa^2=\iota \jmath\kappa=\beta$, with $\beta\in\mathbb{R}\setminus\{0\}$.
    
 Moreover, the most suitable approach to emulate real-space formulation is through WL processing, which inherently requires operating with augmented-dimension vectors. 
To this end, the $4n$-dimensional augmented vector is defined as:
\begin{equation}\label{augvector}
\bar{\mathbf{x}}(t)=\left[\mathbf{x}^{\texttt{T}}(t), \mathbf{x}^{\kappa^{\texttt{T}}}(t), \mathbf{x}^{\iota^{\texttt{T}}}(t), \mathbf{x}^{\jmath^{\texttt{T}}}(t)\right]^{\texttt{T}},
\end{equation}
which is composed of the following auxiliary processes:
\begin{align*}
\mathbf{x}^{\iota}(t)&=\mathbf{x}_r(t)+\iota\mathbf{x}_\iota(t)-\jmath\mathbf{x}_{\jmath}(t)-\kappa\mathbf{x}_{\kappa}(t),\\
\mathbf{x}^{\jmath}(t)&=\mathbf{x}_r(t)-\iota\mathbf{x}_\iota(t)+\jmath\mathbf{x}_{\jmath}(t)-\kappa\mathbf{x}_{\kappa}(t),\\
\mathbf{x}^{\kappa}(t)&=\mathbf{x}_r(t)-\iota\mathbf{x}_\iota(t)-\jmath\mathbf{x}_{\jmath}(t)+\kappa\mathbf{x}_{\kappa}(t).
\end{align*}

In parallel, the corresponding real-valued vector is given by
\[
\mathbf{x}^r(t)=\big[\mathbf{x}_r^{\texttt{T}}(t), \mathbf{x}_\iota^{\texttt{T}}(t), \mathbf{x}_{\jmath}^{\texttt{T}}(t), \mathbf{x}_{\kappa}^{\texttt{T}}(t)\big]^{\texttt{T}}.
\]
Consequently, the augmented vector $\bar{\mathbf{x}}(t)$ and the real vector $\mathbf{x}^r(t)$ can be directly related as follows:
\begin{equation*}
\bar{\mathbf{x}}(t)=\bar{\mathcal{A}}\mathbf{x}^r(t),\quad
\bar{\mathcal{A}}=\begin{bmatrix}
1 & \iota & \jmath & \kappa\\
1 & -\iota & -\jmath & \kappa\\
1 & \iota & -\jmath & -\kappa\\
1 & -\iota & \jmath & -\kappa
\end{bmatrix} \otimes \mathbf{I}_n.
\end{equation*}

For convenience, the following operators are introduced for any vector $\mathbf{x}(t) \in \mathbb{Q}_{\beta}^n$:
\begin{equation}\label{eq:operators_D}
    \bar{\mathcal{D}}^{\mathbf{x}}(t) \triangleq \bar{\mathcal{A}} \diag\left(\mathbf{x}^r(t)\right) \bar{\mathcal{A}}^{-1}, \quad 
    {\mathcal{D}}^{\mathbf{x}}(t) \triangleq {\mathcal{A}} \diag\left(\mathbf{x}^r(t)\right) \bar{\mathcal{A}}^{-1},
\end{equation}
where $\mathcal{A} = \begin{bmatrix}1 & \iota & \jmath & \kappa\end{bmatrix} \otimes \mathbf{I}_n$.

Furthermore, the correlation matrix of the real-valued vector is defined as $\boldsymbol{\Gamma}_{\mathbf{x}^r}(t,s)\triangleq \E\big[\mathbf{x}(t)\mathbf{x}^{r^\texttt{T}}(s)\big]$. Concurrently, the {\it pseudo} cross-correlation matrices between $\mathbf{x}(t)$ and $\mathbf{y}(s)\in\mathbb{Q}_\beta^n$ are formulated as:
\begin{equation*}\label{pseudo_cross}
\boldsymbol{\Gamma}^{\beta}_{\mathbf{x}\mathbf{y}}(t,s) \triangleq \E\big[\mathbf{x}(t)\mathbf{y}^{\texttt{H}_{\rho}}(s)\big], \quad \text{with } \rho = \begin{cases} 
1, & \text{if } \beta > 0, \\ 
-1, & \text{if } \beta < 0.
\end{cases}
\end{equation*}
where the auxiliary operator is given by $\mathbf{y}^{\texttt{H}_\rho}(s)=\mathbf{y}^{(\rho)^{\texttt{T}}}(s)$, and $\mathbf{y}^{(\rho)}(t)$ is characterized by:
\begin{equation*}\label{transformacion_alpha}
\mathbf{y}^{(\rho)}(t)=\mathbf{y}_r(t)-\iota\mathbf{y}_{\iota}(t)+{\jmath\mathbf{y}_{\jmath}(t)}/{\rho}+{\kappa\mathbf{y}_{\kappa}(t)}/{\rho}, \quad \rho \in \{1, -1\}.
\end{equation*}
In the particular case where $\mathbf{x}(t)=\mathbf{y}(t)$, the corresponding {\it pseudo} autocorrelation matrix is denoted by $\boldsymbol{\Gamma}^{\beta}_{\mathbf{x}}(t,s)$, which simplifies to $\boldsymbol{\Gamma}^{\beta}_{\mathbf{x}}(t)$ for $t=s$.

It is well known that WL processing within the $\beta$-quaternion framework shares an algebraic isomorphism with real-valued formulations, meaning that both paradigms provide equivalent estimation performance under identical conditions. However, and this is crucial, operating in hypercomplex domains unlocks unique computational advantages that are inaccessible when the problem is strictly confined to the real field. These computational benefits arise from exploiting specific properness conditions, based on the vanishing of certain correlation structures. By exploiting these properness features, the dimensionality of the problem can be reduced, decreasing the overall computational load without any degradation in estimation accuracy. Consequently, the exploration and characterization of these properness features have attracted significant attention recently in various fields \cite{Xiang201972, Krupinski202472445, e23070856}. The use of such statistical properties enables the design of estimation algorithms that are more efficient than those derived in the real field. Specifically, this paper exploits the first-order properness conditions, introduced by \cite{Navarro2023}, defined below.

\begin{defi}\label{propiedad}
A random process $\mathbf{x}(t)\in\mathbb{Q}_{\beta}^{n}$ is termed $P^{1}_{\beta}$-proper (respectively, $N^{1}_{\beta}$-proper) if there exists a $\beta>0$ (respectively, $\beta<0$) such that the functions $\boldsymbol{\Gamma}^{\beta}_{\mathbf{x}\mathbf{x}^{\nu}}(t,s)$ are identically zero for $\nu=\iota,\jmath,\kappa$ and all $t, s\in\mathbb{N}$.

Similarly, the cross $P^{1}_{\beta}$-properness (respectively, cross $N^{1}_{\beta}$-properness) between two random signals $\mathbf{x}(t), \mathbf{y}(s)\in\mathbb{Q}^n_{\beta}$ is established if a value $\beta>0$ (respectively, $\beta<0$) can be found for which the functions $\boldsymbol{\Gamma}^{\beta}_{\mathbf{x}\mathbf{y}^{\nu}}(t,s)$ are zero $\forall t, s\in\mathbb{N}$ and $\nu=\iota,\jmath,\kappa$.

Furthermore, $\mathbf{x}(t)$ and $\mathbf{y}(s)$ are said to be jointly $P^{1}_{\beta}$-proper (respectively, jointly $N^{1}_{\beta}$-proper) provided that they are both individually and cross $P^{1}_{\beta}$-proper (respectively, $N^{1}_{\beta}$-proper).
\end{defi}

 
 \section{Problem Formulation}\label{sec:problem_formulation}
 Modern cyber-physical systems often rely on multiple sensors operating under adverse conditions, where measurements may be affected by communication-induced degradation, information losses, malicious data manipulations, and correlated noise disturbances. To capture these characteristics within a unified framework, a $\beta$-quaternion multidimensional signal observed from multiple sensors is considered, where the measurements are assumed to be simultaneously affected by fading phenomena and mixed attacks (including DoS and deception attacks). Moreover, the model considers the autocorrelation of each individual noise, alongside the cross-correlations between the signal and measurement noises at the same time step and with a one-step delay. The mathematical model adopted throughout this paper is presented below.

\subsection{Signal Model}
The signal $\mathbf{x}(t) \in \mathbb{Q}^n_{\beta}$ to be estimated is modeled by a $\beta$-quaternion discrete-time dynamical system as follows:
\begin{equation}\label{eqestado}
\mathbf{x}(t+1) = \boldsymbol{\phi}_1(t)\mathbf{x}(t) + \boldsymbol{\phi}_2(t)\mathbf{x}^{\kappa}(t) + \boldsymbol{\phi}_3(t)\mathbf{x}^{\iota}(t)+ \boldsymbol{\phi}_4(t)\mathbf{x}^{\jmath}(t) + \boldsymbol{\omega}(t), \quad t \geq 0, 
\end{equation}
where $\boldsymbol{\phi}_l(t)\in \mathbb{Q}^{n \times n}_{\beta}$, for $l=1,2,3,4$, are known deterministic state transition matrices, and $\boldsymbol{\omega}(t)\in \mathbb{Q}^n_{\beta}$ is a $\beta$-quaternion white noise vector, with {\it pseudo} variance matrix $\mathbf{Q}(t)$. 
The initial signal $\mathbf{x}(0)$ is assumed to have  {\it pseudo} variance $\mathbf{P}_0$.

In this framework, the appropriate processing requires the use of augmented vector forms \eqref{augvector} to fully capture the second-order statistical information of the system. This approach, referred to as WL processing, is equivalent to its real-space counterpart. Therefore, the augmented signal vector can be expressed as follows:
\begin{equation} \label{eqestadoaug2}
\bar{\mathbf{x}}(t+1)=\bar{\boldsymbol{\Phi}}(t)\bar{\mathbf{x}}(t)
  +\bar{\boldsymbol{\omega}}(t), \quad t\geq 0,
\end{equation}
where
       $
    \bar{\boldsymbol{\Phi}}(t)=\begin{bmatrix}
    \boldsymbol{\phi}_1(t)&\boldsymbol{\phi}_2(t)&\boldsymbol{\phi}_3(t)&\boldsymbol{\phi}_4(t)\\
    \boldsymbol{\phi}_2^{\kappa}(t)&\boldsymbol{\phi}_1^{\kappa}(t)&\boldsymbol{\phi}_4^{\kappa}(t)&\boldsymbol{\phi}_3^{\kappa}(t)\\
    \boldsymbol{\phi}_3^{\iota}(t)&\boldsymbol{\phi}_4^{\iota}(t)&\boldsymbol{\phi}_1^{\iota}(t)&\boldsymbol{\phi}_2^{\iota}(t)\\
    \boldsymbol{\phi}_4^{\jmath}(t)&\boldsymbol{\phi}_3^{\jmath}(t)&\boldsymbol{\phi}_2^{\jmath}(t)&\boldsymbol{\phi}_1^{\jmath}(t)
    \end{bmatrix}.
$

\subsection{Fading Measurement Model}
Due to wireless channel conditions, including multipath propagation, shadowing effects, and environmental disturbances, the measurements acquired by each of the $N$ sensors are subject to stochastic degradation, commonly referred to as fading, which produces attenuation and distortion of the received measurements. Thus, the fading measurement for the $i$-th sensor can be expressed as follows:
\begin{equation}\label{eqobs}
\mathbf{z}^{(i)}(t) =  \boldsymbol{\lambda}^{(i)}(t)\star\mathbf{x}(t) + \boldsymbol{\upsilon}^{(i)}(t), 
\quad t \geq 1,
\end{equation}
for $i = 1, 2, \dots, N$, and the $\beta$-quaternion white noise $\boldsymbol{\upsilon}^{(i)}(t)\in\mathbb{Q}^n_{\beta}$ has {\it pseudo} variance matrix $\mathbf{R}^{(i)}(t)$. 
Moreover, the fading gain that models random attenuation effects in the sensor measurements is given by the $n$-dimensional $\beta$-quaternion vector $\boldsymbol{\lambda}^{(i)}(t)=[\lambda_{1}^{(i)}(t),\ldots,\lambda_{n}^{(i)}(t)]^{\mathtt{T}}\in\mathbb{Q}_\beta^{n}$, where the components $\lambda_{l\nu}^{(i)}(t)$, for $l=1,2,\ldots,n$, $\nu=r,\iota,\jmath,\kappa$, are assumed to be independent random variables defined on a subinterval of $[0,1]$, with arbitrary probability distributions characterized by known mean $\E\big[\boldsymbol{\lambda}_{l\nu}^{(i)}(t)\big]=\mu_{l\nu}^{(i)}(t)$ and variance $\Var(\boldsymbol{\lambda}_{l\nu}^{(i)}(t))=\sigma_{l\nu}^{(i)^2}(t)$.  
In particular, the mean values $\mu_{l\nu}^{(i)}(t)$ indicate the average proportion of the true signal captured by the sensor, whereas the variances $\sigma_{l\nu}^{{(i)}^2}(t)$ quantify the volatility of the channel, describing how this proportion fluctuates over time. Consequently, larger variances correspond to less consistent and less reliable measurements.

As a particular case, when $\lambda_{l\nu}^{(i)}(t)$ follows a Bernoulli distribution, the proposed model captures the case of missing measurements, where the signal are randomly present or absent.

Moreover, the following hypotheses over the processes involved in equations \eqref{eqestado} and \eqref{eqobs} are assumed:

\textbf{Assumption 1:} The noises $\boldsymbol{\omega}(t), \boldsymbol{\upsilon}^{(i)}(t)\in\mathbb{Q}^n_{\beta}$  are correlated both at the same time instant and across consecutive time instants, i.e., $\Gamma^{\beta}_{{\boldsymbol{\omega}}{\boldsymbol{\upsilon}}^{(i)}}(t,s)={\mathbf{T}}^{(i)}(t)\delta_{t,s-1}+{\mathbf{S}}^{(i)}(t)\delta_{t,s}$, $\forall t, s\in\mathbb{N}$. 

\textbf{Assumption 2:} The measurement noises $\boldsymbol{\upsilon}^{(i)}(t)$ and $\boldsymbol{\upsilon}^{(j)}(t)$ are mutually independent for $i \neq j$, $\forall t$.

Accordingly, the $4n$-dimensional augmented fading measurement model for \\$i = 1, 2, \dots, N$ is given by:
\begin{equation}
\bar{\mathbf{z}}^{(i)}(t)
=\bar{\mathcal{D}}^{{\boldsymbol{\lambda}^{(i)}}}(t)\bar{\mathbf{x}}(t)
  +\bar{\boldsymbol{\upsilon}}^{(i)}(t), \quad t\geq 1,
\label{eqobsrealaug2}
\end{equation}
where $\bar{\mathcal{D}}^{{\boldsymbol{\lambda}^{(i)}}}(t)$ is defined in \eqref{eq:operators_D}.
    In addition, $\Gamma^{\beta}_{\bar{\boldsymbol{\omega}}}(t,s)=\bar{\mathbf{Q}}(t)\delta_{t,s}$, $\Gamma^{\beta}_{\bar{\boldsymbol{\upsilon}}^{(i)}}(t,s)=\bar{\mathbf{R}}^{(i)}(t)\delta_{t,s}$, and $\Gamma^{\beta}_{\bar{\boldsymbol{\omega}}\bar{\boldsymbol{\upsilon}}^{(i)}}(t,s)=\bar{\mathbf{T}}^{(i)}(t)\delta_{t,s-1}+\bar{\mathbf{S}}^{(i)}(t)\delta_{t,s}$, $\forall t, s\in\mathbb{N}$. 
    
\subsection{Hybrid Attack Model}
In cyber-physical systems, communication channels are often vulnerable to external malicious attacks, particularly in wireless transmission environments, where both data availability and integrity can be compromised. Among the most common security threats in communication networks are DoS attacks, which disrupt data transmission, and deception attacks, which compromise measurement integrity by injecting falsified informations. 

To capture the effect of randomly mixed attacks, the available measurement received from the $i$-th sensor at time $t$ is modeled as in \cite{Tian2024}:
 \begin{equation}\label{eqobsdisp}
\mathbf{y}^{(i)}(t)=\big(\mathbf{1}_n-\boldsymbol{\gamma}^{(i)}(t)\big)\star\big(\big(\mathbf{1}_n-\boldsymbol{\vartheta}^{(i)}(t)\big)\star\mathbf{z}^{(i)}(t)+\boldsymbol{\vartheta}^{(i)}(t)\star\boldsymbol{\xi}^{(i)}(t)\big) +\boldsymbol{\gamma}^{(i)}(t)\star\hat{\mathbf{z}}^{(i)}(t|t-1),\quad t\geq2,
    \end{equation}
for $i=1,2,\dots,N$, with $\mathbf{y}^{(i)}(1) = \mathbf{z}^{(i)}(1)$. 
The $\beta$-quaternion-valued vectors $\boldsymbol{\gamma}^{(i)}(t),\, \boldsymbol{\vartheta}^{(i)}(t)\in\mathbb{Q}_\beta^{n}$ have components $\gamma_{l\nu}^{(i)}(t)$ and $\vartheta_{l\nu}^{(i)}(t)$, for $l=1,2,\dots,n$ and $\nu \in \{r,\iota,\jmath,\kappa\}$, are Bernoulli random variables with known probabilities $P[\gamma_{l\nu}^{(i)}(t)=1]=p_{\gamma l \nu}^{(i)}(t)$ and $P[\vartheta_{l\nu}^{(i)}(t)=1]=p_{\vartheta l \nu}^{(i)}(t)$, representing the occurrence of DoS and deception attacks, respectively. The adversarial falsified signal is modeled as $\boldsymbol{\xi}^{(i)}(t)$, which is a $\beta$-quaternion white noise with {\it pseudo} variance matrix $\mathbf{W}^{(i)}(t)$.

The proposed measurement model captures the effect of randomly mixed attacks, where the received measurement depends on the probability values of $p_{\gamma l\nu}^{(i)}(t)$ and $p_{\vartheta l\nu}^{(i)}(t)$ as follows:
\begin{itemize}
\item For high attack probability values $p_{\gamma l \nu}^{(i)}(t)$, a DoS attack is more likely to occur. In this scenario, data transmission is blocked, and the missing data is replaced with the predicted value $\hat{\mathbf{z}}_{l\nu}^{(i)}(t|t-1)$.
\item For low values of both attack probabilities, $p_{\gamma l \nu}^{(i)}(t)$ and $p_{\vartheta l \nu}^{(i)}(t)$, the incidence of adversarial events is significantly lower. Consequently, the system operates in a secure environment where information is reliably received.
\item For a low value of $p_{\gamma l \nu}^{(i)}(t)$ combined with a high value of $p_{\vartheta l \nu}^{(i)}(t)$, the channel is unlikely to be blocked by a DoS attack, but the system becomes highly vulnerable to deception attacks. Under these conditions, data integrity is highly susceptible to being compromised by injecting the adversary signal $\xi_{l\nu}^{(i)}(t)$.
\end{itemize}

\textbf{Assumption 3:} The initial signal $\mathbf{x}(0)$, the system noises $\boldsymbol{\omega}(t)$ and $\boldsymbol{\upsilon}^{(i)}(t)$, the malicious injected signals $\boldsymbol{\xi}^{(i)}(t)$, and the stochastic processes $\{\boldsymbol{\lambda}^{(i)}(t)\}_{t\geq 1}$, $\{\boldsymbol{\gamma}^{(i)}(t)\}_{t\geq 2}$, and $\{\boldsymbol{\vartheta}^{(i)}(t)\}_{t\geq 2}$ are mutually independent across all sensors $i$ and time steps $t$.

For $i = 1, 2, \dots, N$, the $4n$-dimensional augmented available measurement model is expressed as
\begin{equation}\label{eqobsdispaumentada}
\bar{\mathbf{y}}^{(i)}(t)=\bar{\mathcal{D}}^{\mathbf{1}-{\boldsymbol{\gamma}^{(i)}}}(t)(\bar{\mathcal{D}}^{\mathbf{1}-{\boldsymbol{\vartheta}^{(i)}}}(t)\bar{\mathbf{z}}^{(i)}(t)+\bar{\mathcal{D}}^{{\boldsymbol{\vartheta}^{(i)}}}(t)\bar{\boldsymbol{\xi}}^{(i)}(t))
+\bar{\mathcal{D}}^{{\boldsymbol{\gamma}^{(i)}}}(t)\bar{\hat{\mathbf{z}}}^{(i)}(t|t-1), \quad t\geq 2, 
\end{equation}
 with $\bar{\mathbf{y}}^{(i)}(1)=\bar{\mathbf{z}}^{(i)}(1)$.

\subsection{First-order Properness}
As previously discussed, the present section leverages the computational advantages inherent to 4D hypercomplex algebraic frameworks. In particular, the first-order properness conditions introduced in Definition~\ref{propiedad} are considered. These conditions constitute a natural extension of the concept of $\mathbb{Q}$-properness, originally defined in the classical quaternion domain, to the $\beta$-quaternion setting.
According to the sign of the parameter $\beta$, the process is classified as $P_{\beta}^1$-proper when $\beta > 0$, whereas as $N_{\beta}^1$-proper when $\beta < 0$.

The joint $P^{1}_{\beta}$-properness (respectively, $N^{1}_{\beta}$-properness) of the signal $\mathbf{x}(t)$ and the measurements $\mathbf{y}^{(i)}(t)$ in \eqref{eqestado}-\eqref{eqobsdisp} is established under the following set of conditions:
\begin{itemize}
    \item The initial signal $\mathbf{x}(0)$, alongside the noise perturbations $\boldsymbol{\omega}(t)$ and $\boldsymbol{\upsilon}^{(i)}(t)$ for $i=1,2,\dots,N$, are $P^{1}_{\beta}$-proper (respectively, $N^{1}_{\beta}$-proper);
\item The state transition matrix satisfies a structured block-diagonal formulation given by \[\bar{\boldsymbol{\Phi}}(t)=\diag\left(\boldsymbol{\phi}_1(t), \boldsymbol{\phi}_1^{\kappa}(t), \boldsymbol{\phi}_1^{\iota}(t), \boldsymbol{\phi}_1^\jmath(t)\right)\] for all $t$. 
     \item $\mu_{l\nu}^{(i)}(t)=\mu_{l}^{(i)}(t)$, $\sigma_{l\nu}^{(i)}(t)=\sigma_{l}^{(i)}(t)$, $p_{{\gamma}l\nu}^{(i)}(t)= p_{{\gamma}l}^{(i)}(t)$, and $p_{{\vartheta}l\nu}^{(i)}(t)= p_{{\vartheta}l}^{(i)}(t)$, for $ \nu=r,\iota,\jmath,\kappa$, $l=1,2,\dots,n$, $i=1,2,\dots,N$, for all $t$;
\item The noise processes $\boldsymbol{\omega}(t)$ and $\boldsymbol{\upsilon}^{(i)}(t)$ are cross  $P^{1}_{\beta}$-proper (respectively, cross $N^{1}_{\beta}$-proper), for $i=1,2,\dots,N$.
\end{itemize}

 Under the first-order properness assumptions, the available measurement equation in \eqref{eqobsdispaumentada} can be equivalently represented through the following reduced-dimensional formulation:
\begin{equation}\label{eqobsdisppropia}
{\mathbf{y}}^{(i)}(t)={\mathcal{D}}^{\mathbf{1}-{\boldsymbol{\gamma}^{(i)}}}(t)(\bar{\mathcal{D}}^{\mathbf{1}-{\boldsymbol{\vartheta}^{(i)}}}(t)\bar{\mathbf{z}}^{(i)}(t)+\bar{\mathcal{D}}^{{\boldsymbol{\vartheta}^{(i)}}}(t)\bar{\boldsymbol{\xi}}^{(i)}(t)) 
+{\mathcal{D}}^{{\boldsymbol{\gamma}^{(i)}}}(t)\bar{\hat{\mathbf{z}}}^{(i)}(t|t-1), \quad t\geq 2, 
\end{equation}
 with ${\mathbf{y}}^{(i)}(1)=\boldsymbol{\Lambda}\bar{\mathbf{z}}^{(i)}(1)$, $\boldsymbol{\Lambda}=\left[\mathbf{I}_n,\mathbf{0}_{n\times 3n}\right]$, $i=1,2,\dots,N$. 
    
Moreover, assuming first-order properness conditions, when the operators defined in \eqref{eq:operators_D} are evaluated at any vector $\boldsymbol{\alpha}^{(i)}(t)\in \mathbb{Q}_{\beta}^n$ whose elements are composed of random variables, their mathematical expectations are given by:
\begin{equation}\label{obsprob}
    \bar{\boldsymbol{\Pi}}^{\boldsymbol{\alpha}^{(i)}}(t) \triangleq \E\big[\bar{\mathcal{D}}^{\boldsymbol{\alpha}^{(i)}}(t)\big], \quad
    {\boldsymbol{\Pi}}^{\boldsymbol{\alpha}^{(i)}}(t) \triangleq \E\left[{\mathcal{D}}^{\boldsymbol{\alpha}^{(i)}}(t)\right] = \left[\boldsymbol{\Pi}_{\alpha}^{(i)}(t), \, \mathbf{0}_{n \times 3n}\right],
\end{equation}
where \begin{equation}\label{obsprob1}\boldsymbol{\Pi}_{\alpha}^{(i)}(t) = \diag\left(\E[\alpha_{1r}^{(i)}(t)], \dots, \E[\alpha_{nr}^{(i)}(t)]\right).\end{equation} 

At this point, the distinction between the theoretical derivation of the SFF estimator and its subsequent practical implementation should be emphasized. The mathematical derivations required to solve the filtering problem necessitate operating with the augmented signal and measurement vectors, $\bar{\mathbf{x}}(t)$ and $\bar{\mathbf{z}}^{(i)}(t)$; this is because the available measurements $\mathbf{y}^{(i)}(t)$ are intrinsically defined in terms of these augmented structures. 

However, the resulting estimator does not require the explicit use of these augmented vectors. Ultimately, the final design of the proposed estimator will rely solely on the equivalent lower-dimensional vectors $\mathbf{x}(t)$ and $\mathbf{z}^{(i)}(t)$. Consequently, the computational load is drastically reduced and higher-dimensional operations are avoided, ensuring an efficient algorithmic deployment without any loss of statistical information.

\section{First-Order Proper Centralized Fusion Filter}
To provide a rigorous benchmark for global optimality and pave the way for the equivalence analysis, the CFF is first developed in this section before presenting our sequential approach.
Therefore, the main objective here is to derive an optimal CFF estimator for multidimensional $\beta$-quaternion signals subject to fading measurements, mixed cyber-attacks, and correlated noises. Using a reduced-dimensional state-space model through first-order properness conditions, a computationally efficient CFF algorithm is established. In the centralized fusion architecture, all local sensor measurements are simultaneously  transmitted to a central processor to achieve the optimal global estimation.

For notational convenience, the compact representation of any $N$ processes $\boldsymbol{\alpha}^{(1)}(t), \dots,\linebreak \boldsymbol{\alpha}^{(N)}(t)\in \mathbb{Q}_{\beta}^n$ is denoted by the stacked vector $\vec{\boldsymbol{\alpha}}(t) = [\boldsymbol{\alpha}^{(1)^{\texttt{T}}}(t), \dots,\boldsymbol{\alpha}^{(N)^{\texttt{T}}}(t)]^{\texttt{T}}$.
Based on this representation, the following operators are introduced:
\begin{equation*}\label{eq:operators_D_stacked}
    \bar{\mathcal{D}}^{\vec{\boldsymbol{\alpha}}}(t) \triangleq \bar{\mathcal{L}} \diag\big(\vec{\boldsymbol{\alpha}}^r(t)\big) \bar{\mathcal{L}}^{-1}, \quad
    \mathcal{D}^{\vec{\boldsymbol{\alpha}}}(t) \triangleq \mathcal{L} \diag\big(\vec{\boldsymbol{\alpha}}^r(t)\big) \bar{\mathcal{L}}^{-1},
\end{equation*}
where $\mathcal{L} = \mathbf{I}_N \otimes \mathcal{A}$ and $\bar{\mathcal{L}} = \mathbf{I}_N \otimes \bar{\mathcal{A}}$. Furthermore, the mathematical expectations of these operators are denoted as:
\begin{align*}
\bar{\boldsymbol{\Pi}}^{\vec{\boldsymbol{\alpha}}}(t) &= \E[\bar{\mathcal{D}}^{\vec{\boldsymbol{\alpha}}}(t)] = \diag(\bar{\boldsymbol{\Pi}}^{\boldsymbol{\alpha}^{(1)}}(t),\dots,\bar{\boldsymbol{\Pi}}^{\boldsymbol{\alpha}^{(N)}}(t)), \\
\boldsymbol{\Pi}^{\vec{\boldsymbol{\alpha}}}(t) &= \E[\mathcal{D}^{\vec{\boldsymbol{\alpha}}}(t)] = \diag(\boldsymbol{\Pi}^{\boldsymbol{\alpha}^{(1)}}(t),\dots,\boldsymbol{\Pi}^{\boldsymbol{\alpha}^{(N)}}(t)),
\end{align*}
with $\bar{\boldsymbol{\Pi}}^{\boldsymbol{\alpha}^{(i)}}(t)$ and $\boldsymbol{\Pi}^{\boldsymbol{\alpha}^{(i)}}(t)$ defined in \eqref{obsprob}, for $i=1,2,\dots,N$. To facilitate the subsequent analysis, the following notation is introduced: \begin{equation}\label{Pi_vecalpha}\boldsymbol{\Pi}_{\vec{\alpha}}(t) \triangleq \diag\left(\boldsymbol{\Pi}_{\alpha}^{(1)}(t), \dots, \boldsymbol{\Pi}_{\alpha}^{(N)}(t)\right),\end{equation} with 
${\boldsymbol{\Pi}}_{\alpha}^{{(i)}}(t)$ given in \eqref{obsprob1}.

To derive the recursive equations of the filter, the measurements from each sensor given in \eqref{eqobsdisppropia} must be stacked into a single vector at each time instant as $\vec{\mathbf{y}}(t)$. Consequently, the centralized formulation is developed based on the following compact representation of the system:
\begin{equation}
\vec{\mathbf{y}}(t)
={\mathcal{D}}^{\mathbf{1}-\vec{\boldsymbol{\gamma}}}(t)
\left(\bar{\mathcal{D}}^{1-\vec{\boldsymbol{\vartheta}}}(t)\vec{\bar{\mathbf{z}}}(t)
+\bar{\mathcal{D}}^{\vec{\boldsymbol{\vartheta}}}(t)\vec{\bar{\boldsymbol{\xi}}}(t)\right)+{\mathcal{D}}^{\vec{\boldsymbol{\gamma}}}(t)\vec{\bar{\hat{\mathbf{z}}}}(t|t-1),
\quad t\geq 2,
\label{eqobsdisppropia22}
\end{equation}
where the initial condition is $\vec{\mathbf{y}}(1)=\big(\mathbf{I}_N\otimes\boldsymbol{\Lambda}\big)\vec{\bar{\mathbf{z}}}(1)$, and the stacked fading measurements $ \vec{\bar{\mathbf{z}}}(t)$ are given by:
 \begin{equation}
 \vec{\bar{\mathbf{z}}}(t)
=\bar{\mathcal{D}}^{\vec{\boldsymbol{\lambda}}}(t)\bar{\mathcal{C}}\bar{\mathbf{x}}(t)
  +\vec{\bar{\boldsymbol{\upsilon}}}(t), \quad t\geq 1,
\label{eqobsrealaug}
 \end{equation}
with $\bar{\mathcal{C}}=\mathbf{1}_N\otimes\mathbf{I}_{4n}$.

Consequently, the CFF problem is addressed using the equations given in \eqref{eqestadoaug2}, \eqref{eqobsdisppropia22}, and \eqref{eqobsrealaug}, that is, it involves finding the optimal estimator of the signal $x(t)$ from the innovations, defined as 
$\boldsymbol{\epsilon}(t) \triangleq\vec{\mathbf{y}}(t) - \hat{\vec{\mathbf{y}}}(t|t-1)$,
where $\hat{\vec{\mathbf{y}}}(t|t-1)$ denotes the one-step predictor of the stacked measurement vector $\vec{\mathbf{y}}(t)$.
The following theorem presents the recursive equations for obtaining the globally optimal CFF estimator $\hat{\mathbf{x}}(t|t)$, along with its associated filtering errors for each component $\mathbf{x}_l(t)$, for $l=1, 2, \dots, n$, denoted by $\epsilon^c_{{\mathbb{Q}_{\beta}}}\!\left(\mathbf{x}_l(t)\right)$.

To ensure compactness in the subsequent theorems and proofs, the stacked vectors $\vec{\boldsymbol{\theta}}(t), \vec{\boldsymbol{\zeta}}(t), \vec{\boldsymbol{\chi}}(t) \in \mathbb{Q}_{\beta}^{nN}$ are introduced, whose elements $\boldsymbol{\theta}^{(i)}(t), \boldsymbol{\zeta}^{(i)}(t), \boldsymbol{\chi}^{(i)}(t) \in \mathbb{Q}_{\beta}^{n}$, for $i=1,2,\dots,N$, are defined as:
\begin{align*}
\boldsymbol{\theta}^{(i)}(t) &\triangleq (\mathbf{1}_n-\boldsymbol{\gamma}^{(i)}(t) ) \star(\mathbf{1}_n-\boldsymbol{\vartheta}^{(i)}(t) )\star \boldsymbol{\lambda}^{(i)}(t), \\
\boldsymbol{\zeta}^{(i)}(t)  &\triangleq  (\mathbf{1}_n-\boldsymbol{\gamma}^{(i)}(t) ) \star(\mathbf{1}_n-\boldsymbol{\vartheta}^{(i)}(t) ), \\
\boldsymbol{\chi}^{(i)}(t)  &\triangleq  (\mathbf{1}_n-\boldsymbol{\gamma}^{(i)}(t) ) \star\boldsymbol{\vartheta}^{(i)}(t),
\end{align*}
where $\boldsymbol{\tau}^{(i)}(t) = [\boldsymbol{\tau}_{1}^{(i)^\texttt{T}}(t), \dots, \boldsymbol{\tau}_{n}^{(i)^\texttt{T}}(t)]^{\texttt{T}} \in \mathbb{Q}_\beta^n$, for $\boldsymbol{\tau} \in \{\boldsymbol{\theta}, \boldsymbol{\zeta}, \boldsymbol{\chi}\}$. 

Observed that, $\boldsymbol{\zeta}_{l\nu}^{(i)}(t)$ and $\boldsymbol{\chi}_{l\nu}^{(i)}(t)$, for $l=1,2,\dots,n$, and $\nu=r,\iota,\jmath,\kappa$, are independent Bernoulli random variables with known probabilities $P[\zeta_{l\nu}^{(i)}(t)=1]=(1-p_{\gamma l \nu}^{(i)}(t))\cdot(1-p_{\vartheta l \nu}^{(i)}(t))$ and $P[\chi_{l\nu}^{(i)}(t)=1]=(1-p_{\gamma l \nu}^{(i)}(t))\cdot p_{\vartheta l \nu}^{(i)}(t)$. Moreover, $\theta_{l\nu}^{(i)}(t)$, for $l=1,2,\dots,n$, and $\nu=r,\iota,\jmath,\kappa$, are assumed to be independent random variables defined on a subinterval of $[0,1]$, with arbitrary probability distributions characterized by the known mean and variance given by:
\begin{align*}
\E\big[\theta_{l\nu}^{(i)}(t)\big] &= \mu_{l\nu}^{(i)}(t) \big(1 - p_{\gamma l\nu}^{(i)}(t)\big)\big(1 - p_{\vartheta l\nu}^{(i)}(t)\big), \\
\Var\big(\theta_{l\nu}^{(i)}(t)\big) &= \sigma_{l\nu}^{(i)^2}(t) \big(1 - p_{\gamma l\nu}^{(i)}(t)\big)\big(1 - p_{\vartheta l\nu}^{(i)}(t)\big) + \mu_{l\nu}^{(i)^2}(t) \Var\big(\zeta_{l\nu}^{(i)}(t)\big), 
\end{align*}
where $\mu_{l\nu}^{(i)}(t)$ and $\sigma_{l\nu}^{(i)^2}(t)$ denote the mean and variance of the fading component $\lambda_{l\nu}^{(i)}(t)$, respectively.

\begin{teo}\label{teo3}
Based on the state-space formulation \eqref{eqestadoaug2} and \eqref{eqobsdisppropia22}--\eqref{eqobsrealaug}, the globally optimal CFF estimator $\hat{\mathbf{x}}_c(t|t)$ is determined by the following recursive equation:
\begin{equation}
\label{filter theorem}\hat{\mathbf{x}}_c(t|t)=\hat{\mathbf{x}}_c(t|t-1)+\boldsymbol{\Theta}(t)\boldsymbol{\Omega}^{{-1}}(t){\boldsymbol{\epsilon}}(t),
\end{equation}
where the state predictor $\hat{\mathbf{x}}_c(t+1|t)$ is calculated as
\begin{equation}
\label{predictor theorem}
\hat{\mathbf{x}}_c(t+1|t)=\boldsymbol{\phi}_1(t)\hat{\mathbf{x}}_c(t|t)+\mathbf{H}(t)\boldsymbol{\epsilon}(t),
\end{equation}
with $\mathbf{H}(t)=\mathbf{S}(t){\boldsymbol{\Pi}}_{\vec{\zeta}}(t)\boldsymbol{\Omega}^{{-1}}(t)$, where ${\boldsymbol{\Pi}}_{\vec{\zeta}}(t)$ is given in \eqref{Pi_vecalpha}, and $\mathbf{S}(t)=\big[\mathbf{S}^{(1)}(t),\dots, \mathbf{S}^{(N)}(t)\big]$. The corresponding initial conditions are established as $\mathbf{H}(1)=\mathbf{S}(1)\boldsymbol{\Omega}^{{-1}}(1)$ and $\hat{\mathbf{x}}_c(0|0)=\hat{\mathbf{x}}_c(1|0)=\mathbf{0}_{n\times 1}$. 

The associated innovation ${\boldsymbol{\epsilon}}(t)$ is evaluated according to the expression
\begin{equation}\label{mu theorem}
\boldsymbol{\epsilon}(t)
= \vec{\mathbf{y}}(t)
- \bigg(\boldsymbol{\Pi}_{\vec{\theta}}(t)
+ \boldsymbol{\Pi}_{\vec{\gamma}}(t)\boldsymbol{\Pi}_{\vec{\lambda}}(t)\bigg)\mathcal{C}\hat{\mathbf{x}}_c(t|t-1),
\end{equation}
with ${\boldsymbol{\epsilon}}(1)=\vec{\mathbf{y}}(1)$, and the matrix $\mathcal{C}=\mathbf{1}_N\otimes\mathbf{I}_{n}$. In this context, the matrix $\boldsymbol{\Theta}(t)$ is derived as follows
\begin{equation}
\label{Theta theorem}\boldsymbol{\Theta}(t)=\mathbf{P}_c(t|t-1)\mathcal{C}^{\texttt{T}}\boldsymbol{\Pi}_{\vec{\theta}}(t)+\mathbf{T}(t-1)\boldsymbol{\Pi}_{\vec{\zeta}}(t),
\end{equation}
with $\boldsymbol{\Theta}(1)=\mathbf{D}(1)\mathcal{C}^{\texttt{T}}\boldsymbol{\Pi}_{\vec{\lambda}}(1)+\mathbf{T}(0)$,  where $\mathbf{T}(t)=\big[\mathbf{T}^{(1)}(t),\dots, \mathbf{T}^{(N)}(t)\big]$ and $\mathbf{D}(1)$ is computed as \begin{equation}\label{D(1)}\mathbf{D}(1)=\boldsymbol{\phi}_1(0)\mathbf{P}_0\boldsymbol{\phi}_1^{\texttt{H}_\rho}(0)+\mathbf{Q}(0).\end{equation}

Moreover, the innovation {\it pseudo} covariance matrix $\boldsymbol{\Omega}(t)$ satisfies the following expression:
\begin{align}
\label{Omega theorem}
\boldsymbol{\Omega}(t)=&\boldsymbol{\Psi}(t)+\boldsymbol{\Pi}_{\vec{\theta}}(t)\mathcal{C}\mathbf{P}_c(t|t-1)\mathcal{C}^{\texttt{T}}\boldsymbol{\Pi}_{\vec{\theta}}(t)+\boldsymbol{\Pi}_{\vec{\zeta}}(t)\mathbf{R}(t)\boldsymbol{\Pi}_{\vec{\zeta}}(t)
+\boldsymbol{\Pi}_{\vec{\chi}}(t)\mathbf{W}(t)\boldsymbol{\Pi}_{\vec{\chi}}(t)\nonumber\\&+\boldsymbol{\Pi}_{\vec{\theta}}(t)\mathcal{C}\mathbf{T}(t-1)\boldsymbol{\Pi}_{\vec{\zeta}}(t)+\boldsymbol{\Pi}_{\vec{\zeta}}(t)\mathbf{T}^{\texttt{H}_{\rho}}(t-1)\mathcal{C}^{\texttt{T}}\boldsymbol{\Pi}_{\vec{\theta}}(t),\\
\boldsymbol{\Omega}(1)=&\boldsymbol{\Psi}(1)+\mathbf{R}(1)+\boldsymbol{\Pi}_{\vec{\lambda}}(1)\mathcal{C}\mathbf{D}(1)\mathcal{C}^{\texttt{T}}\boldsymbol{\Pi}_{\vec{\lambda}}(1)+\boldsymbol{\Pi}_{\vec{\lambda}}(1)\mathcal{C}\mathbf{T}(0)+{\mathbf{T}}^{\texttt{H}_{\rho}}(0)\mathcal{C}^{\texttt{T}}\boldsymbol{\Pi}_{\vec{\lambda}}(1),
\end{align} 
 where $\mathbf{R}(t)=\diag\big(\mathbf{R}^{(1)}(t),\dots, \mathbf{R}^{(N)}(t)\big)$, $\mathbf{W}(t)=\diag\big(\mathbf{W}^{(1)}(t),\dots, \mathbf{W}^{(N)}(t)\big)$, and $\boldsymbol{\Psi}(t)=\diag(\boldsymbol{\Psi}^{(1)}(t),\dots,\boldsymbol{\Psi}^{(N)}(t))$. \\The diagonal entries $\boldsymbol{\Psi}^{(i)}(t)=\diag\big(\psi_1^{(i)}(t),\dots,\psi_n^{(i)}(t)\big)$ are computed via the equation
\begin{multline}
\label{central Xi}
\psi_l^{(i)}(t)  =  4\Big\{ 
 \Var(\theta_{lr}^{(i)}(t))
   \E[x_{lr}^{2}(t)] 
 + \Var(\zeta_{lr}^{(i)}(t))
   \E[\upsilon_{lr}^{(i)^2}(t)]   \\ +\Var(\gamma_{lr}^{(i)}(t))
   (2 p_{\vartheta l}^{(i)}(t)-1) 
  \mu_{lr}^{(i)^2}(t)
   \E[\hat{x}_{lr}^{2}(t|t-1)] 
 + \Var(\chi_{lr}^{(i)}(t))
   \E[\xi_{lr}^{(i)^2}(t)] \\
+\mu_{lr}^{(i)}(t) \Var(\zeta_{lr}^{(i)}(t))\bigg(\E[\omega_{lr}(t-1)\upsilon_{lr}^{(i)}(t)]+\E[\omega_{lr}(t-1)\upsilon_{lr}^{(i)}(t)]\bigg)
\Big\},\end{multline} 
for $i=1,2,\dots, N$ and $l=1,2,\dots,n$, with $\psi_l^{(i)}(1)  =  4 \sigma_{lr}^{(i)^2}(1) \E[x_{lr}^{2}(1)]$. The terms $\E\big[\upsilon_{lr}^{(i)^2}(t)\big]$, $\E\big[\xi_{lr}^{(i)^2}(t)\big]$, $\E[\omega_{lr}(t-1)\upsilon_{lr}^{(i)}(t)]$, $\E\big[\hat{x}_{lr}^{2}(t|t-1)\big]$, and $\E\big[x_{lr}^2(t)\big]$ are obtained from $\mathbf{R}(t)$, $\mathbf{W}(t)$, $\mathbf{T}(t-1)$, $\boldsymbol{\Gamma}_{\hat{\mathbf{x}}_c}^{\beta}(t|t-1)$, and $\mathbf{D}(t)=\boldsymbol{\Gamma}_{\mathbf{x}}^{\beta}(t)$, respectively, where
\begin{equation}\label{local d}\mathbf{D}(t+1)=\boldsymbol{\phi}_1(t)\mathbf{D}(t)\boldsymbol{\phi}_1^{\texttt{H}_\rho}(t)+\mathbf{Q}(t).
\end{equation}

Furthermore, the filtering error {\it pseudo} covariance matrices $\mathbf{P}_c(t|t)$ are updated as follows:
\begin{equation}
\label{P filter theorem}
\mathbf{P}_c(t|t)=\mathbf{P}_c(t|t-1)-\boldsymbol{\Theta}(t)\boldsymbol{\Omega}^{{-1}}(t)\boldsymbol{\Theta}^{{\texttt{H}_{\rho}}}(t),
\end{equation}
where $\mathbf{P}_c(0|0)=\mathbf{P}_0$, and the prediction error {\it pseudo} covariance $\mathbf{P}_c(t+1|t)$ propagates through the equation
\begin{equation}
\label{P predictor theorem}
\begin{split}
\mathbf{P}_c(t+1|t) &= \boldsymbol{\phi}_1(t)\mathbf{P}_c(t|t)\boldsymbol{\phi}_1^{\texttt{H}_{\rho}}(t)+\mathbf{Q}(t)-\boldsymbol{\phi}_1(t)\boldsymbol{\Theta}(t)\mathbf{H}^{{\texttt{H}_{\rho}}}(t) \\
&\quad -\mathbf{H}(t)\boldsymbol{\Theta}^{{\texttt{H}_{\rho}}}(t)\boldsymbol{\phi}_1^{\texttt{H}_{\rho}}(t)-\mathbf{H}(t)\boldsymbol{\Omega}(t)\mathbf{H}^{{\texttt{H}_{\rho}}}(t),
\end{split}
\end{equation}
with $\mathbf{P}_c(1|0)=\mathbf{D}(1)$.

Finally, the filtering error metric for each component $\mathbf{x}_l(t)$ of the signal vector is given by
\begin{equation*}
\label{error}
\epsilon^c_{{\mathbb{Q}_{\beta}}}\left(\mathbf{x}_l(t)\right)=\bigg((|\beta|+1)/2|\beta|\bigg)\mathcal{R}\left\{\mathbf{[P}_c(t|t)]_{ll}\right\}, \hspace{1mm} l=1,2,\dots,n.
\end{equation*}
\end{teo}

The proof of this theorem is detailed in Appendix~\ref{appendixA}.

\begin{obs}\label{CFFcualquierbeta}
The CFF algorithm, given in Theorem~\ref{teo3} allows the computation of the CFF estimator for any value of $\beta$, simply by setting $\rho = 1$ if $\beta$ is positive and $\rho = -1$ if $\beta$ is negative.
\end{obs}

\begin{obs}\label{obsCFF}
It should be emphasized that the CFF estimator obtained from Theorem~\ref{teo3} is optimal and mathematically identical to what would be achieved through a traditional real-field formulation. However, the application of the first-order properness conditions successfully reduces the dimension of the problem, since the measurements employed are reduced from dimension $4nN$ to $nN$. Consequently, the number of required operations is minimized, resulting in a more efficient CFF algorithm that preserves accuracy. In terms of computational complexity, there is a substantial reduction from $O(64N^3n^3)$ under the conventional WL framework to $O(N^3n^3)$ under first-order properness, thereby significantly alleviating the overall computational burden.
\end{obs}

\section{First-Order Proper Sequential Fusion Filter}

In this section, the SFF problem for $\beta$-quaternion signals with fading measurements and mixed attacks is investigated. By utilizing the measurements under first-order properness conditions \eqref{eqobsdisppropia}, a more efficient SFF algorithm is intended to be derived. 

Unlike centralized fusion schemes, which process the entire block of measurements from all sensors simultaneously at each instant, the proposed SFF incorporates the sensor information in a successive manner. To this end, the following measurement sets are introduced:
\begin{equation*}\label{eq_seq_obs_i}
\mathbf{Y}_{i}(t)=\big[\vec{\mathbf{y}}(1),\dots, \vec{\mathbf{y}}(t-1),\mathbf{y}^{(1)}(t),\dots,\mathbf{y}^{(i)}(t) \big]
\end{equation*}
and 
\begin{equation*}\label{eq_seq_obs_all}
\mathbf{Y}(t)=\big[\vec{\mathbf{y}}(1),\dots, \vec{\mathbf{y}}(t)\big].
\end{equation*}
Let $\hat{\mathbf{x}}^{(i)}(t|t)=\E[\mathbf{x}(t)|\mathbf{Y}_i(t)]$, $\hat{\boldsymbol{\upsilon}}^{(i|i-1)}(t|t)=\E[\boldsymbol{\upsilon}^{(i)}(t)|\mathbf{Y}_{i-1}(t)]$, and $\hat{\boldsymbol{\omega}}_s(t|t)=\E[\boldsymbol{\omega}(t)|\mathbf{Y}(t)]$ denote the estimates of $\mathbf{x}(t)$, $\boldsymbol{\upsilon}^{(i)}(t)$, and $\boldsymbol{\omega}(t)$ based on the measurement sets $\mathbf{Y}_i(t)$, $\mathbf{Y}_{i-1}(t)$, and $\mathbf{Y}(t)$, respectively.
The proposed SFF is characterized by the following two-stage procedure:

\begin{enumerate}
\item \textbf{Sequential estimate updating.} By setting the initial intermediate estimator $\hat{\mathbf{x}}^{(0)}(t|t)$, which coincides with the predictor $\hat{\mathbf{x}}(t|t-1)$, the sensor measurements are  sequentially processed. At each step $i$ (for $i=1, \dots, N$), the current estimate $\hat{\mathbf{x}}^{(i)}(t|t)$ is obtained by updating the preceding estimate $\hat{\mathbf{x}}^{(i-1)}(t|t)$ with the new information provided by the measurement $\mathbf{y}^{(i)}(t)$. In this manner, sensor data is  progressively incorporated, so that each intermediate estimator accumulates all data processed up to that point.
\item \textbf{Obtaining the global fusion estimate.}
Once the N observations have been sequentially processed, the resulting estimator $\hat{\mathbf{x}}^{(N)}(t|t)$ incorporates the combined data from all the sensors. Consequently, this estimator yields the global SFF estimate, $\hat{\mathbf{x}}_s(t|t)=\hat{\mathbf{x}}^{(N)}(t|t)$.
\end{enumerate}
The following theorem gives the recursive formulas to compute the sequential filter $\hat{\mathbf{x}}_s(t|t)$ and its associated filtering error $\epsilon^s_{{\mathbb{Q}}_{\beta}}$.

\begin{teo}\label{teo4}
Based on the system described by \eqref{eqestadoaug2}, \eqref{eqobsrealaug2}, and \eqref{eqobsdisppropia}, the SFF estimator $\hat{\mathbf{x}}_s(t|t)$ is obtained from the intermediate estimates $\hat{\mathbf{x}}^{(i)}(t|t)$ for $i=1,2,\dots,N$, computed via the following recursive formulation:
\begin{equation}\label{sequential filter}\hat{\mathbf{x}}^{(i)}(t|t)=\hat{\mathbf{x}}^{(i-1)}(t|t)+\boldsymbol{\Theta}^{(i)}(t)\boldsymbol{\Omega}^{(i)^{-1}}(t){\boldsymbol{\epsilon}}^{(i)}(t).\end{equation}
where $\hat{\mathbf{x}}^{(0)}(t|t)=\hat{\mathbf{x}}_s(t|t-1)$.

The innovations ${\boldsymbol{\epsilon}}^{(i)}(t)$ are computed as
\begin{align}\label{sequential mu}
{\boldsymbol{\epsilon}}^{(i)}(t) &= {\mathbf{y}}^{(i)}(t)-{\boldsymbol{\Pi}}_{\theta}^{{(i)}}(t)\hat{{\mathbf{x}}}^{(i-1)}(t|t)-\boldsymbol{\Pi}_{\gamma}^{{(i)}}(t){\boldsymbol{\Pi}}_{\lambda}^{{(i)}}(t)\hat{{\mathbf{x}}}_s(t|t-1)-{\boldsymbol{\Pi}}_{\zeta}^{{(i)}}(t)\hat{\boldsymbol{\upsilon}}^{(i|i-1)}(t|t),\\
\label{sequential mu3}
{\boldsymbol{\epsilon}}^{(i)}(1)&={\mathbf{y}}^{(i)}(1)-{\boldsymbol{\Pi}}_{\lambda}^{{(i)}}(1)\hat{{\mathbf{x}}}^{(i-1)}(1|1)-\hat{\boldsymbol{\upsilon}}^{(i|i-1)}(1|1),
\end{align}
where 
${\boldsymbol{\Pi}}_{\alpha}^{{(i)}}(t)$ is defined in \eqref{obsprob1}, and $\hat{\boldsymbol{\upsilon}}^{(i|l)}(t|t)$ is computed, for $l< i$, as
\begin{equation}\label{pred upsilon}
\hat{\boldsymbol{\upsilon}}^{(i|l)}(t|t)=\hat{\boldsymbol{\upsilon}}^{(i|l-1)}(t|t)+\mathcal{V}^{(i,l)}(t)\boldsymbol{\Omega}^{(l)^{-1}}(t)\boldsymbol{\epsilon}^{(l)}(t),
\end{equation}
with  $\hat{\boldsymbol{\upsilon}}^{(i|0)}(t|t)=\mathbf{0}_{n\times 1}$.
Additionally, for $l < i$, the matrix $\mathcal{V}^{(i,l)}(t)$ is calculated through the expression:
\begin{align}\label{ve}
\mathcal{V}^{(i,l)}(t)&=\mathcal{F}^{(i,l-1)}(t){\boldsymbol{\Pi}}_{\theta}^{{(l)}}(t)+\mathcal{G}^{(i,l|l-1)}(t){\boldsymbol{\Pi}}_{\zeta}^{{(l)}}(t),\\
\label{ve1}
\mathcal{V}^{(i,l)}(1)&=\mathcal{F}^{(i,l-1)}(1){\boldsymbol{\Pi}}_{\lambda}^{{(l)}}(1)+\mathcal{G}^{(i,l|l-1)}(1),
\end{align}
where $\mathcal{F}^{(i,l)}(t)$ and $\mathcal{G}^{(i,l|l-1)}(t)$ are computed as follows:
\begin{align}\label{vx}
\mathcal{F}^{(i,l)}(t)&=\mathcal{F}^{(i,l-1)}(t)-\mathcal{V}^{(i,l)}(t)\boldsymbol{\Omega}^{(l)^{-1}}(t)\boldsymbol{\Theta}^{(l)^{\texttt{H}_{\rho}}}(t),\\
\label{vtildev}
\mathcal{G}^{(i,l+1|l)}(t)&=\mathcal{G}^{(i,l+1|l-1)}(t)-\mathcal{V}^{(i,l)}(t)\boldsymbol{\Omega}^{(l)^{-1}}(t)\mathcal{V}^{{(l+1,l)}^{\texttt{H}_{\rho}}}(t),
\end{align}
with $\mathcal{F}^{(i,0)}(t)=\mathbf{T}^{(i)^{\texttt{H}_{\rho}}}(t-1)$, and $\mathcal{G}^{(i,l|0)}(t)=\mathbf{R}^{(i)}(t)\delta_{i,l}$.

Moreover, the matrix $\boldsymbol{\Theta}^{(i)}(t)$ is given by
\begin{align}\label{sequential theta1}\boldsymbol{\Theta}^{(i)}(t)&=\mathbf{P}^{(i-1)}(t|t)\boldsymbol{\Pi}_{\theta}^{(i)}(t)+\mathcal{F}^{{(i,i-1)}^{{\texttt{H}_{\rho}}}}(t)\boldsymbol{\Pi}_{\zeta}^{(i)}(t),\\
\label{sequential theta3}\boldsymbol{\Theta}^{(i)}(1)&=\mathbf{P}^{(i-1)}(1|1)\boldsymbol{\Pi}_{\lambda}^{(i)}(1)+\mathcal{F}^{{(i,i-1)}^{{\texttt{H}_{\rho}}}}(1).
\end{align}

The {\it pseudo} covariance matrix corresponding to the innovations $\boldsymbol{\Omega}^{(i)}(t)$ is computed according to the expression:
\begin{align}\label{sequential omega1}
\boldsymbol{\Omega}^{(i)}(t) &=\boldsymbol{\Psi}^{(i)}(t)+ 
    \boldsymbol{\Pi}_{\theta}^{(i)}(t)
    \mathbf{P}^{(i-1)}(t|t)
    \boldsymbol{\Pi}_{\theta}^{(i)}(t) +
\boldsymbol{\Pi}_{\chi}^{(i)}(t)
\mathbf{W}^{(i)}(t)
\boldsymbol{\Pi}_{\chi}^{(i)}(t)
\nonumber\\&+\boldsymbol{\Pi}_{\theta}^{(i)}(t)\mathcal{F}^{{(i,i-1)}^{{\texttt{H}_{\rho}}}}(t)\boldsymbol{\Pi}_{\zeta}^{(i)}(t)+\boldsymbol{\Pi}_{\zeta}^{(i)}(t)\mathcal{F}^{(i,i-1)}(t)\boldsymbol{\Pi}_{\theta}^{(i)}(t) +  \boldsymbol{\Pi}_{\zeta}^{(i)}(t)\mathcal{G}^{(i,i|i-1)}(t)
 \boldsymbol{\Pi}_{\zeta}^{(i)}(t),\\
\label{sequential omega3}\boldsymbol{\Omega}^{(i)}(1)&=\boldsymbol{\Psi}^{(i)}(1)+\boldsymbol{\Pi}_{\lambda}^{(i)}(1)\mathbf{P}^{(i-1)}(1|1)\boldsymbol{\Pi}_{\lambda}^{(i)}(1)+\boldsymbol{\Pi}_{\lambda}^{(i)}(1)\mathcal{F}^{{(i,i-1)}^{{\texttt{H}_{\rho}}}}(1)\nonumber\\&+\mathcal{F}^{(i,i-1)}(1){\boldsymbol{\Pi}}_{\boldsymbol{\lambda}}^{(i)}(1)+\mathcal{G}^{(i,i|i-1)}(1).
\end{align}
In these formulations, 
$\boldsymbol{\Psi}^{(i)}(t)=\diag\big(\psi_1^{(i)}(t),\dots,\psi_n^{(i)}(t)\big)$ is a diagonal matrix whose elements, for $i=1,2,\dots, N$ and $l=1,2,\dots,n$, are given in \eqref{central Xi}, 
with the terms  $ \E\big[\upsilon_{lr}^{(i)^2}(t)\big]$, $ \E\big[\xi_{lr}^{(i)^2}(t)\big]$, $\E[\omega_{lr}(t-1)\upsilon_{lr}^{(i)}(t)]$, $\E\big[\hat{x}_{lr}^{2}(t|t-1)\big]$ and  $\E\big[x_{lr}^2(t)\big] $ computed from ${\mathbf{R}^{(i)}}(t)$, ${\mathbf{W}^{(i)}}(t)$, $\mathbf{T}^{(i)}(t-1)$, $\boldsymbol{\Gamma}_{\hat{\mathbf{x}}_s}^{\beta}(t|t-1)$ and $ \mathbf{D}(t)$ given in \eqref{local d}, respectively.

In addition, the {\it pseudo} covariance matrices of the sequential filtering errors $\mathbf{P}_s(t|t)=\mathbf{P}^{(N)}(t|t)$, are calculated from $\mathbf{P}^{(i)}(t|t)$, given by
\begin{equation}\label{sequential P filter}
\mathbf{P}^{(i)}(t|t)=\mathbf{P}^{(i-1)}(t|t)-\boldsymbol{\Theta}^{(i)}(t)\boldsymbol{\Omega}^{(i)^{-1}}(t)\boldsymbol{\Theta}^{(i)^{\texttt{H}_{\rho}}}(t),
\end{equation}
where $\mathbf{P}^{(0)}(t|t)=\mathbf{P}_s(t|t-1)$.

Consequently, the filtering error for each component $x_l(t)$ of $\mathbf{x}(t)$ is
\begin{equation*}\label{sequential error}
\epsilon^s_{{\mathbb{Q}}_{\beta}}(x_l(t))\!=\!\bigg((|\beta|+1)/2|\beta|\bigg)\mathcal{R}\left\{[\mathbf{P}_{s}(t|t)]_{ll}\right\},\, l=1,2,\dots,n.
\end{equation*}

Furthermore, the sequential fusion predictor $\hat{\mathbf{x}}_s(t+1|t)$ is given by
\begin{equation}\label{sequential predictor}
\hat{\mathbf{x}}_s(t+1|t)=\boldsymbol{\phi}_1(t)\hat{\mathbf{x}}_s(t|t)+\hat{\boldsymbol{\omega}}_s(t|t),
\end{equation}
where $\hat{\mathbf{x}}_s(1|0)=\mathbf{0}_{n\times 1}$ and $\hat{\boldsymbol{\omega}}_s(t|t)=\hat{\boldsymbol{\omega}}^{(N)}(t|t)$ is recursively computed for $i=1,\dots,N$ as:
\begin{equation} \label{pred w}
\hat{\boldsymbol{\omega}}^{(i)}(t|t)=\hat{\boldsymbol{\omega}}^{(i-1)}(t|t)+\mathcal{W}^{(i)}(t)\boldsymbol{\Omega}^{(i)^{-1}}(t)\boldsymbol{\epsilon}^{(i)}(t),
\end{equation}
with $\hat{\boldsymbol{\omega}}^{(0)}(t|t)=\mathbf{0}_{n\times 1}$. Here, $\mathcal{W}^{(i)}(t)$ is given by
\begin{align}\label{we}
\mathcal{W}^{(i)}(t)&=\mathcal{H}^{(i-1)}(t)\boldsymbol{\Pi}_{\theta}^{(i)}(t)+\mathcal{J}^{(i|i-1)}(t)\boldsymbol{\Pi}_{\zeta}^{(i)}(t),\\
\label{we1}
\mathcal{W}^{(i)}(1)&=\mathcal{H}^{(i-1)}(1)\boldsymbol{\Pi}_{\lambda}^{(i)}(1)+\mathcal{J}^{(i|i-1)}(1),
\end{align}
where $\mathcal{H}^{(i)}(t)$ and $\mathcal{J}^{(i+1|i)}(t)$ are calculated as follows:
\begin{align}\label{wx}
\mathcal{H}^{(i)}(t)&=\mathcal{H}^{(i-1)}(t)-\mathcal{W}^{(i)}(t)\boldsymbol{\Omega}^{(i)^{-1}}(t)\boldsymbol{\Theta}^{(i)^{\texttt{H}_{\rho}}}(t),\\
\label{wtildev}\mathcal{J}^{(i+1|i)}(t)&=\mathcal{J}^{(i+1|i-1)}(t)-\mathcal{W}^{(i)}(t)\boldsymbol{\Omega}^{(i)^{-1}}(t)\mathcal{V}^{{(i+1,i)}^{{\texttt{H}_{\rho}}}}(t),
\end{align}
with $\mathcal{H}^{(0)}(t)=\mathbf{0}_{n\times n}$ and $\mathcal{J}^{(i|0)}(t)=\mathbf{S}^{(i)}(t)$.

The {\it pseudo} covariance matrix of the sequential prediction errors $\mathbf{P}_s(t+1|t)$ is computed as
\begin{equation}\label{sequential P predictor}
\mathbf{P}_s(t+1|t)=\boldsymbol{\phi}_1(t)\mathbf{P}_s(t|t)\boldsymbol{\phi}_1^{\texttt{H}_{\rho}}(t)+\boldsymbol{\phi}_1(t)\mathcal{H}_s^{\texttt{H}_{\rho}}(t)+\mathcal{H}_s(t)\boldsymbol{\phi}_1^{\texttt{H}_{\rho}}(t)+\mathcal{K}_s(t),
\end{equation}
where $\mathbf{P}_s(1|0)=\mathbf{D}(1)$ (with $\mathbf{D}(1)$ defined in \eqref{D(1)}), $\mathcal{H}_s(t)=\mathcal{H}^{(N)}(t)$ and $\mathcal{K}_s(t)=\mathcal{K}^{(N)}(t)$, computed from $\mathcal{K}^{(i)}(t)$, given by
\begin{equation}\label{tildew}
\mathcal{K}^{(i)}(t)=\mathcal{K}^{(i-1)}(t)-\mathcal{W}^{(i)}(t)\boldsymbol{\Omega}^{(i)^{-1}}(t)\mathcal{W}^{(i)^{\texttt{H}_{\rho}}}(t),
\end{equation}
with $\mathcal{K}^{(0)}(t)=\mathbf{Q}(t)$.
\end{teo}
The proof of this theorem is detailed in Appendix~\ref{appendixB}.

\begin{obs}\label{SFFcualquierbeta}
Similar to Remark~\ref{CFFcualquierbeta}, the SFF algorithm derived from Theorem~\ref{teo4} can be applied to any value of $\beta$, using the same selection rule for $\rho$ depending on the sign of $\beta$.
\end{obs}
\begin{obs}\label{obsSFF}
In line with Remark ~\ref{obsCFF}, the proposed SFF estimator is equivalent to its real-field counterpart. Under first-order properness conditions, the dimension of the processed measurements per sensor successfully reduces from $4n$ to $n$. Consequently, the sequential processing mechanism avoids dealing with large-scale matrices, leading to a highly efficient SFF algorithm. In terms of computational complexity, the burden is significantly alleviated from $O(64\big(N(N+1)/2\big)n^3)$ under the WL framework to $O(\big(N(N+1)/2\big)n^3)$ under first-order properness. This yields a substantial reduction in the overall computational effort without loss of accuracy.
\end{obs}

\section{Equivalence Performance Between the Centralized and Sequential Fusion Filters}
This section investigates the mathematical relationship between the proposed SFF estimator and the centralized fusion framework. Specifically, an analytical study is conducted to assess whether both architectures yield identical state estimations, thereby determining the conditions under which the SFF estimator preserves global optimality.

It is important to note that the equivalence between CFF and SFF estimators—and, consequently, the optimality of the latter—is not guaranteed in all circumstances, especially when cross-correlations exist between the signal and measurement noises. A clear example of this limitation is found in reference \cite{YAN20133607}, which develops sequential and distributed fusion filters for systems where measurement noise is correlated with each other and with signal noise at the previous time instant. However, the sequential algorithm in \cite{YAN20133607} omits the explicit terms for the measurement noise estimators, resulting in a suboptimal filter.

In contrast, this paper considers more comprehensive correlation conditions, in which the measurement and signal noises are autocorrelated and cross-correlated at the same and at the previous time instants. 

\begin{teo}
For the system given by equations \eqref{eqestadoaug2}, \eqref{eqobsrealaug2} and \eqref{eqobsdisppropia}, under the model assumptions, the estimation accuracy of the SFF estimator \eqref{sequential filter} and its filtering error {\it pseudo} covariance \eqref{sequential P filter} are numerically equivalent to the CFF estimator \eqref{filter theorem} and its filtering error {\it pseudo} covariance \eqref{P filter theorem} under the same initial values, namely, $\hat{\mathbf{x}}_s(t|t)=\hat{\mathbf{x}}_c(t|t)$ and $\mathbf{P}_s(t|t)=\mathbf{P}_c(t|t)$.
\end{teo}
\begin{pf}
Supose that $\hat{\mathbf{x}}_s(t|t-1)=\hat{\mathbf{x}}_c(t|t-1)\triangleq\hat{\mathbf{x}}(t|t-1)$ and $\mathbf{P}_s(t|t-1)=\mathbf{P}_c(t|t-1)\triangleq\mathbf{P}(t|t-1)$. The objective is to prove that $\hat{\mathbf{x}}_s(t|t)=\hat{\mathbf{x}}_c(t|t)$ and $\mathbf{P}_s(t|t)=\mathbf{P}_c(t|t)$. By iterating \eqref{sequential filter} and $\eqref{sequential P filter}$, the following equivalent expressions are obtained
\begin{align}\label{filter comparation}
\hat{\mathbf{x}}_s(t|t)&=\hat{\mathbf{x}}_s(t|t-1)+\sum_{l=1}^{N}\boldsymbol{\Theta}^{(l)}(t)\boldsymbol{\Omega}^{(l)^{-1}}(t)\boldsymbol{\epsilon}^{(l)}(t),\\
\label{filter P comparation}
\mathbf{P}_s(t|t)&=\mathbf{P}_s(t|t-1)-\sum_{l=1}^{N}\boldsymbol{\Theta}^{(l)}(t)\boldsymbol{\Omega}^{(l)^{-1}}(t)\boldsymbol{\Theta}^{(l)^{\texttt{H}_{\rho}}}(t).
\end{align}
Comparing the CFF estimator \eqref{filter theorem} with the SFF estimator \eqref{filter comparation}, as well as \eqref{P filter theorem} with \eqref{filter P comparation}, shows that demonstrating $\hat{\mathbf{x}}_s(t|t)=\hat{\mathbf{x}}_c(t|t)$ and $\mathbf{P}_s(t|t)=\mathbf{P}_c(t|t)$ is equivalent to proving that:
\begin{align}\label{resto filtro}
\boldsymbol{\Theta}(t)\boldsymbol{\Omega}^{-1}(t)\boldsymbol{\epsilon}(t)&=\sum_{l=1}^{N}\boldsymbol{\Theta}^{(l)}(t)\boldsymbol{\Omega}^{(l)^{-1}}(t))\boldsymbol{\epsilon}^{(l)}(t),\\
\label{resto P filtro}
\boldsymbol{\Theta}(t)\boldsymbol{\Omega}^{-1}(t)\boldsymbol{\Theta}^{\texttt{H}_{\rho}}(t)&=\sum_{l=1}^{N}\boldsymbol{\Theta}^{(l)}(t)\boldsymbol{\Omega}^{(l)^{-1}}(t)\boldsymbol{\Theta}^{(l)^{\texttt{H}_{\rho}}}(t).
\end{align}
Next, \eqref{resto filtro} and \eqref{resto P filtro} are proven using mathematical induction for any number of sensors $N$ at time $t$, based on the assumptions above.

For $N=1$, clearly,
\begin{equation*}
\boldsymbol{\Theta}(t)\boldsymbol{\Omega}^{-1}(t)\boldsymbol{\epsilon}(t)=\boldsymbol{\Theta}^{(1)}(t)\boldsymbol{\Omega}^{(1)^{-1}}(t)\boldsymbol{\epsilon}^{(1)}(t).
\end{equation*}

For $N=2$, by using \eqref{mu theorem}, \eqref{Theta theorem}, and \eqref{Omega theorem}, a more compact formulation can be adopted by introducing the following definitions, for $i,j=1,2$:
\begin{align}\label{CasosCS}
\mathbf{A}_i&=\begin{cases}\mathbf{P}(t|t-1)\boldsymbol{\Pi}_{\theta}^{(i)}(t)+\mathbf{T}^{(i)}(t-1)\boldsymbol{\Pi}_{\zeta}^{(i)}(t), \quad t\geq2,\\
\mathbf{D}(1)\boldsymbol{\Pi}_{\lambda}^{(i)}(1)+\mathbf{T}^{(i)}(0), \quad t=1,
\end{cases}\\
\mathbf{B}_i&=\begin{cases}{\mathbf{y}}^{(i)}(t)-{\boldsymbol{\Pi}}_{\theta}^{{(i)}}(t)\hat{{\mathbf{x}}}(t|t-1)-\boldsymbol{\Pi}_{\gamma}^{{(i)}}(t){\boldsymbol{\Pi}}_{\lambda}^{{(i)}}(t)\hat{{\mathbf{x}}}(t|t-1), \quad t\geq2,\\
{\mathbf{y}}^{(i)}(1),\quad t=1,
\end{cases}\\
\boldsymbol{\Omega}_{ij}&=\begin{cases}\boldsymbol{\Psi}^{(ij)}(t)+ 
 \boldsymbol{\Pi}_{\theta}^{(i)}(t)
    \mathbf{P}(t|t-1)
    \boldsymbol{\Pi}_{\theta}^{(j)}(t) 
 +  \boldsymbol{\Pi}_{\zeta}^{(i)}(t)\mathbf{R}^{(ij)}(t)
 \boldsymbol{\Pi}_{\zeta}^{(j)}(t)+ \boldsymbol{\Pi}_{\chi}^{(i)}(t)
\mathbf{W}^{(ij)}(t)\delta_{i,j}\\\quad\quad\times
\boldsymbol{\Pi}_{\chi}^{(j)}(t)+\boldsymbol{\Pi}_{\theta}^{(i)}(t)\mathbf{T}^{(j)}(t-1)\boldsymbol{\Pi}_{\zeta}^{(j)}(t)+\boldsymbol{\Pi}_{\zeta}^{(i)}(t)\mathbf{T}^{(i)^{\texttt{H}_{\rho}}}(t-1)\boldsymbol{\Pi}_{\theta}^{(j)}(t), \quad t\geq2,\\
\boldsymbol{\Psi}^{(ij)}(1)+ 
 \boldsymbol{\Pi}_{\lambda}^{(i)}(t)
    \mathbf{D}(1)
    \boldsymbol{\Pi}_{\lambda}^{(j)}(t) 
 +  \mathbf{R}^{(ij)}(1)+\boldsymbol{\Pi}_{\lambda}^{(i)}(1)\mathbf{T}^{(j)}(0)\\\quad\quad+\mathbf{T}^{(i)^{\texttt{H}_{\rho}}}(0)\boldsymbol{\Pi}_{\lambda}^{(j)}(1), \quad t=1,
\end{cases}
\end{align}
where $\boldsymbol{\Psi}^{(ij)}(t)=\boldsymbol{\Psi}^{(i)}(t)$, 
$\mathbf{R}^{(ij)}(t)=\mathbf{R}^{(i)}(t)$, and 
$\mathbf{W}^{(ij)}(t)=\mathbf{W}^{(i)}(t)$ when $i=j$; otherwise, for $i\neq j$, $\boldsymbol{\Psi}^{(ij)}(t)=\mathbf{R}^{(ij)}(t)=\mathbf{W}^{(ij)}(t)=\mathbf{0}_{n\times n}$, and 
\begin{equation}\label{CasosCS2}
\boldsymbol{\Omega}_{ij}(t)=\begin{cases}
    \boldsymbol{\Pi}_{\theta}^{(i)}(t)
    \mathbf{P}(t|t-1)
    \boldsymbol{\Pi}_{\theta}^{(j)}(t) 
+\boldsymbol{\Pi}_{\theta}^{(i)}(t)\mathbf{T}^{(j)}(t-1)\boldsymbol{\Pi}_{\zeta}^{(j)}(t)\\\quad\quad+\boldsymbol{\Pi}_{\zeta}^{(i)}(t)\mathbf{T}^{(i)^{\texttt{H}_{\rho}}}(t-1)\boldsymbol{\Pi}_{\theta}^{(j)}(t),\quad t\geq2\\
    \boldsymbol{\Pi}_{\lambda}^{(i)}(1)
    \mathbf{D}(1)
    \boldsymbol{\Pi}_{\lambda}^{(j)}(1) 
+\boldsymbol{\Pi}_{\lambda}^{(i)}(1)\mathbf{T}^{(j)}(0)+\mathbf{T}^{(i)^{\texttt{H}_{\rho}}}(0)\boldsymbol{\Pi}_{\lambda}^{(j)}(1),\quad t=1.
\end{cases}
\end{equation}
The proof is presented for the equations corresponding to $t \geq 2$. The case $t=1$ can be established analogously.
Subsequently, applying the Banachiewicz inversion formula for block matrices, it follows that
\begin{align*}
\boldsymbol{\Theta}(t)\boldsymbol{\Omega}^{-1}(t)\boldsymbol{\epsilon}(t)
&=\begin{bmatrix}
\mathbf{A}_1 & \mathbf{A}_2
\end{bmatrix}\begin{bmatrix}
\boldsymbol{\Omega}_{11} & \boldsymbol{\Omega}_{12}\\
\boldsymbol{\Omega}_{21} & \boldsymbol{\Omega}_{22}
\end{bmatrix}^{-1}\begin{bmatrix}
\mathbf{B}_1 \\ \mathbf{B}_2
\end{bmatrix}\nonumber\\&=\begin{bmatrix}
\mathbf{A}_1 & \mathbf{A}_2
\end{bmatrix}\begin{bmatrix}
\boldsymbol{\Omega}_{11}^{-1}+\boldsymbol{\Omega}_{11}^{-1}\boldsymbol{\Omega}_{12}\boldsymbol{\Delta}^{-1}\boldsymbol{\Omega}_{21} \boldsymbol{\Omega}_{11}^{-1}& -\boldsymbol{\Omega}_{11}^{-1}\boldsymbol{\Omega}_{12}\boldsymbol{\Delta}^{-1}\\
-\boldsymbol{\Delta}^{-1}\boldsymbol{\Omega}_{21}\boldsymbol{\Omega}_{11}^{-1} & \boldsymbol{\Delta}^{-1}
\end{bmatrix}\begin{bmatrix}
\mathbf{B}_1 \\ \mathbf{B}_2
\end{bmatrix}
\nonumber\\
&=\mathbf{A}_1\boldsymbol{\Omega}_{11}^{-1}\mathbf{B}_1+(\mathbf{A}_2-\mathbf{A}_1\boldsymbol{\Omega}_{11}^{-1}\boldsymbol{\Omega}_{12})\boldsymbol{\Delta}^{-1}(\mathbf{B}_2-\boldsymbol{\Omega}_{21}\boldsymbol{\Omega}_{11}^{-1}\mathbf{B}_1)
\end{align*}
where $\boldsymbol{\Delta}=\boldsymbol{\Omega}_{22}-\boldsymbol{\Omega}_{21}\boldsymbol{\Omega}_{11}^{-1}\boldsymbol{\Omega}_{12}$ is the Schur complement. 

Then, each term is evaluated individually. Noting that $\mathbf{P}^{(0)}(t|t)=\mathbf{P}(t|t-1)$, $\hat{\mathbf{x}}^{(0)}(t|t)=\hat{\mathbf{x}}(t|t-1)$, $\mathcal{F}^{(1,0)}(t)=\mathbf{T}^{(1)^{\texttt{H}_{\rho}}}(t-1)$ and $\mathcal{G}^{(1,1|0)}(t)=\mathbf{R}^{(1)}(t)$, follows that
\begin{equation*}
\mathbf{A}_1\boldsymbol{\Omega}_{11}^{-1}\mathbf{B}_1=\boldsymbol{\Theta}^{(1)}(t)\boldsymbol{\Omega}^{(1)^{-1}}(t)\boldsymbol{\epsilon}^{(1)}(t),
\end{equation*}
By operating and employing the expressions \eqref{sequential theta1}, \eqref{sequential P filter} and \eqref{vx}, the following relation follows:
\begin{equation*}
\mathbf{A}_2-\mathbf{A}_1\boldsymbol{\Omega}_{11}^{-1}\boldsymbol{\Omega}_{12}=\boldsymbol{\Theta}^{(2)}(t).
\end{equation*}

Next, by manipulating the Schur complement and using \eqref{sequential theta1}, \eqref{ve}, \eqref{sequential P filter}, and \eqref{vx}, the following expression is obtained:
\begin{equation}\label{Deltaomega}
\boldsymbol{\Delta}=\boldsymbol{\Omega}_{22}-\boldsymbol{\Omega}_{21}\boldsymbol{\Omega}_{11}^{-1}\boldsymbol{\Omega}_{12}=\boldsymbol{\Omega}^{(2)}(t).
\end{equation}

For the last term, after straightforward algebraic manipulations and using the expressions \eqref{sequential theta1}, \eqref{sequential filter}, and \eqref{pred upsilon}, follows that:
\begin{equation}\label{equiv epsilon}
\mathbf{B}_2-\boldsymbol{\Omega}_{21}\boldsymbol{\Omega}_{11}^{-1}\mathbf{B}_1=\boldsymbol{\epsilon}^{(2)}(t).
\end{equation}

Therefore, the following expression is verified:
\begin{equation*}
\boldsymbol{\Theta}(t)\boldsymbol{\Omega}^{-1}(t)\boldsymbol{\epsilon}(t)=\boldsymbol{\Theta}^{(1)}(t)\boldsymbol{\Omega}^{(1)^{-1}}(t)\boldsymbol{\epsilon}^{(1)}(t)+\boldsymbol{\Theta}^{(2)}(t)\boldsymbol{\Omega}^{(2)^{-1}}(t)\boldsymbol{\epsilon}^{(2)}(t).
\end{equation*}
As a consequence, \eqref{resto filtro} holds for $N=2$.

Assuming that \eqref{resto filtro} holds for $ N-1$, with $ N \geq 3$, the equivalence is next proven for $N$.

To show that \eqref{resto filtro} also holds for $N$, the following notation is introduced.
Firstly, for any $N$ processes $\boldsymbol{\alpha}^{(1)}(t), \dots, \boldsymbol{\alpha}^{(N)}(t) \in \mathbb{Q}^{n}_{\beta}$, the vectors $\breve{\boldsymbol{\alpha}}_1(t) \triangleq \big[ \boldsymbol{\alpha}^{(1)^{\texttt{T}}}(t),\dots,\boldsymbol{\alpha}^{(N-1)^{\texttt{T}}}(t) \big]^{\texttt{T}}$ and $\breve{\boldsymbol{\alpha}}_2(t) \triangleq \boldsymbol{\alpha}^{(N)}(t)$ are established. Moreover, the following compact matrices are defined:
\begin{align}\label{eq_compact_vectors}
\breve{\mathbf{S}}_1(t) &= [\mathbf{S}^{(1)}(t),\dots, \mathbf{S}^{(N-1)}(t)], & \breve{\mathbf{S}}_2(t) &= \mathbf{S}^{(N)}(t); \nonumber \\
\breve{\mathbf{T}}_1(t) &= [\mathbf{T}^{(1)}(t),\dots, \mathbf{T}^{(N-1)}(t)], & \breve{\mathbf{T}}_2(t) &= \mathbf{T}^{(N)}(t); \nonumber \\
\breve{\mathbf{R}}_1(t) &= \diag(\mathbf{R}^{(1)}(t),\dots, \mathbf{R}^{(N-1)}(t)), & \breve{\mathbf{R}}_2(t) &= \mathbf{R}^{(N)}(t); \nonumber \\
\breve{\mathbf{W}}_1(t) &= \diag(\mathbf{W}^{(1)}(t),\dots, \mathbf{W}^{(N-1)}(t)), & \breve{\mathbf{W}}_2(t) &= \mathbf{W}^{(N)}(t); \nonumber \\
\breve{\bar{\mathcal{D}}}_1^{{\boldsymbol{\tau}}}(t) &\triangleq \breve{\bar{\mathcal{L}}}\diag\big(\breve{\boldsymbol{\tau}}_1^r(t)\big)\breve{\bar{\mathcal{L}}}^{-1}, &  \breve{\bar{\mathcal{D}}}_2^{{\boldsymbol{\tau}}}(t) &\triangleq {\bar{\mathcal{A}}}\diag\big(\breve{\boldsymbol{\tau}}_2^r(t)\big){\bar{\mathcal{A}}}^{-1};\nonumber \\
 \breve{\mathcal{D}}_1^{{\boldsymbol{\tau}}}(t) &\triangleq \breve{\mathcal{L}}\diag\big(\breve{\boldsymbol{\tau}}_1^r(t)\big)\breve{\bar{\mathcal{L}}}^{-1}, & \breve{\mathcal{D}}_2^{{\boldsymbol{\tau}}}(t) &\triangleq {\mathcal{A}}\diag\big(\breve{\boldsymbol{\tau}}_2^r(t)\big){\bar{\mathcal{A}}}^{-1};
\end{align}
with $\breve{\bar{\mathcal{L}}}=\mathbf{I}_{N-1}\otimes\bar{\mathcal{A}}$, and $\breve{\mathcal{L}}=\mathbf{I}_{N-1}\otimes{\mathcal{A}}$.

Therefore, usign \eqref{eq_compact_vectors}, the measurements in \eqref{eqobsrealaug2} and \eqref{eqobsdisppropia} take the following form for $q=1,2$:
\begin{align}\label{new observations1}
\breve{\bar{\mathbf{z}}}_q^{(i)}(t)
&=\breve{\bar{\mathcal{D}}}_q^{{\boldsymbol{\lambda}}}(t)\breve{\bar{\mathcal{C}}}_q\bar{\mathbf{x}}(t)
  +\breve{\bar{\boldsymbol{\upsilon}}}_q(t)\\
 \breve{\mathbf{y}}_q(t)&=\breve{\mathcal{D}}^{\mathbf{1}-{\boldsymbol{\gamma}}}_q(t)\big(\breve{\bar{\mathcal{D}}}_q^{\mathbf{1}-{\boldsymbol{\vartheta}}}(t)\breve{\bar{\mathbf{z}}}_q(t)+\breve{\bar{\mathcal{D}}}_q^{{\boldsymbol{\vartheta}}}(t)\breve{\bar{\boldsymbol{\xi}}}_q(t)\big)
+\breve{\mathcal{D}}_q^{{\boldsymbol{\gamma}}}(t)\breve{\bar{\boldsymbol{\Pi}}}_q^{{\boldsymbol{\lambda}}}(t)\breve{\bar{\mathcal{C}}}_q{\bar{\hat{\mathbf{x}}}}(t|t-1),\label{new observations2}
\end{align}
where $\breve{\bar{\mathcal{C}}}_1=\mathbf{1}_{N-1}\otimes\mathbf{I}_{4n}$, $\breve{\bar{\mathcal{C}}}_2=\mathbf{I}_{4n}$, $\boldsymbol{\Gamma}_{\boldsymbol{\omega}\breve{\boldsymbol{\upsilon}}_q}^{\beta}(t,s)=\breve{\mathbf{T}}_q(t)\delta_{t,s-1}+\breve{\mathbf{S}}_q(t)\delta_{t,s}$ and $\boldsymbol{\Gamma}_{\breve{\boldsymbol{\upsilon}}_q}^{\beta}(t)=\breve{\mathbf{R}}_q(t)$.

By applying an argument similar to the case \( N = 2 \) to the newly defined measurements \eqref{new observations1}-\eqref{new observations2}, \eqref{resto filtro} holds for $N$ sensors.

Equivalently, the proof that $\hat{\mathbf{x}}_s(t+1|t)=\hat{\mathbf{x}}_c(t+1|t)$ and $\mathbf{P}_s(t+1|t)=\mathbf{P}_c(t+1|t)$, is reduced to demonstrate that
\begin{equation}\label{resto predictor}
\mathbf{H}(t)\boldsymbol{\epsilon}(t)=\sum_{l=1}^{N}\mathcal{W}^{(l)}\boldsymbol{\Omega}^{(l)^{-1}}(t)\boldsymbol{\epsilon}^{(l)}(t)
\end{equation}
which is proven by mathematical induction.

The case for $N=1$ is immediate.

For $N=2$, 
set $\mathbf{S}_i=\mathbf{S}^{(i)}(t){\boldsymbol{\Pi}}_{\zeta}^{(i)}(t)$, for $i=1,2$, and using $\boldsymbol{\Omega}_{ij}(t)$ and $\mathbf{B}_i$ as defined in \eqref{CasosCS}-\eqref{CasosCS2}, then
\begin{align}\label{eqHe}
\mathbf{H}(t)\boldsymbol{\epsilon}(t)&=\mathbf{S}(t){\boldsymbol{\Pi}}_{\vec{\zeta}}(t)\boldsymbol{\Omega}^{{-1}}(t)\boldsymbol{\epsilon}(t)
=\begin{bmatrix}
\mathbf{S}_1 & \mathbf{S}_2
\end{bmatrix}\begin{bmatrix}
\boldsymbol{\Omega}_{11} & \boldsymbol{\Omega}_{12}\\
\boldsymbol{\Omega}_{21} & \boldsymbol{\Omega}_{22}
\end{bmatrix}^{-1}\begin{bmatrix}
\mathbf{B}_1 \\ \mathbf{B}_2
\end{bmatrix}\nonumber\\
&=\mathbf{S}_1\boldsymbol{\Omega}_{11}^{-1}\mathbf{B}_1+(\mathbf{S}_2-\mathbf{S}_1\boldsymbol{\Omega}_{11}^{-1}\boldsymbol{\Omega}_{12})\boldsymbol{\Delta}^{-1}(\mathbf{B}_2-\boldsymbol{\Omega}_{21}\boldsymbol{\Omega}_{11}^{-1}\mathbf{B}_1)
\end{align}
Next, each term in the last equality of \eqref{eqHe} is analyzed. Firstly, from \eqref{we}-\eqref{wtildev}, we have that:
\begin{equation*}
\mathbf{S}_1\boldsymbol{\Omega}_{11}^{-1}\mathbf{B}_1=
\mathcal{W}^{(1)}\boldsymbol{\Omega}^{(1)^{-1}}(t)\boldsymbol{\epsilon}^{(1)}(t)
\end{equation*}
Operating on the second term, and using the equations  \eqref{ve}, \eqref{sequential theta1}, and \eqref{wx}, besides \eqref{Deltaomega} and \eqref{equiv epsilon}, it follows that
\begin{equation*}
(\mathbf{S}_2-\mathbf{S}_1\boldsymbol{\Omega}_{11}^{-1}\boldsymbol{\Omega}_{12})\boldsymbol{\Delta}^{-1}(\mathbf{B}_2-\boldsymbol{\Omega}_{21}\boldsymbol{\Omega}_{11}^{-1}\mathbf{B}_1)=\mathcal{W}^{(2)}(t)\boldsymbol{\Omega}^{(2)^{-1}}(t)\boldsymbol{\epsilon}^{(2)}(t).
\end{equation*}
Therefore, \eqref{resto predictor} is verified for $N=2$.

 Assume that \eqref{resto predictor} holds for $N-1$. Then, by establishing measurements similar to \eqref{new observations1}-\eqref{new observations2} and following a derivation procedure analogous to that used for the case $N=2$, the equivalence \eqref{resto predictor} holds true for $N$ sensors.
 \qed
\end{pf}
 
This means that the estimation accuracy of the sequential fusion predictor and the centralized fusion predictor is the same for $N$ sensors at time $t+1$, that is, $\hat{\mathbf{x}}_s(t+1|t)=\hat{\mathbf{x}}_c(t+1|t)$ and $\mathbf{P}_s(t+1|t)=\mathbf{P}_c(t+1|t)$.

Finally, it can be concluded that the estimation accuracy of the CFF and SFF estimators is the same for $N$ sensors, under the same initial conditions.

\begin{obs}
Although SFF and CFF estimators achieve the same estimation accuracy, the centralized method requires waiting until measurements from all sensors are received before performing the update. Alternatively, sequential fusion approach processes measurements as they arrive, updating the estimate step by step with the most recent data. Therefore, sequential fusion enables real-time estimation.

Moreover, sequential fusion scheme entails a lower computational burden compared to the centralized approach. In centralized fusion estimation, the update typically involves inverting a matrix of dimension $nN\times nN$, since all measurements are processed jointly. By contrast, sequential fusion scheme only requires the inversion of matrices of size $n\times n$ for each updated sensor, significantly reducing computational complexity, especially in large-scale sensor networks.

These characteristics make sequential fusion techniques particularly suitable for practical scenarios where data arrival is asynchronous or subject to delays. For instance, in autonomous vehicle navigation, sensors such as LiDAR, cameras, and GPS often operate at different rates and may experience communication latency. In such cases, sequential fusion framework allows the system to continuously update the vehicle’s state using whichever sensor data is available at each instant, avoiding delays associated with centralized processing.
\end{obs}

 \section{Numerical Results}
 In this section, the behavior and performance of the proposed CFF and SFF estimators are evaluated through two complementary simulation scenarios. 

In the first scenario, the impact of dimensionality reduction under properness conditions is analyzed relative to WL processing, and the estimator's robustness is examined under fading and external attacks. In the second scenario, the practical applicability of the proposed $\beta$-quaternion SFF and CFF algorithms is demonstrated through a more realistic case study based on the equation of motion of a dynamic system, where the analysis under fading and mixed attacks is extended to a physical model.

The numerical simulations were performed using the MATLAB\textregistered{} R2022b (64-bit) environment on a machine equipped with a 13th Gen Intel\textregistered{} Core\texttrademark{} i5-1335U processor (1.30~GHz) and 16~GB of RAM, operating under a 64-bit Windows architecture.

\subsection{Example 1: Simulation Setup}
In this first scenario, the simulation example is based on the discrete-time linear system model defined in \eqref{eqestado}, \eqref{eqobs}, and \eqref{eqobsdisp}. 
All simulations are conducted using the proposed CFF and SFF algorithms under ${P}_{\beta}^1$-properness conditions, with analogous results under ${N}_{\beta}^1$-properness conditions. 
Specifically, $\phi_1(t)=0.3+0.4\iota+0.2\jmath+0.1\kappa$, and the initial covariance matrix of the real signal, $\mathbf{\boldsymbol{\Gamma}}_{\mathbf{x}^r}(0,0)$, is given by
\begin{equation*}
\mathbf{\boldsymbol{\Gamma}}_{\mathbf{x}^r}(0,0)=\begin{bmatrix}
     2|\beta|& 0&0.3&0.6\\
     0& 2|\beta| & 0.6& -0.3\\
    0.3&0.6&2&0\\
     0.6&-0.3&0&2
 \end{bmatrix}
\end{equation*}
 with $\beta>0$.
Regarding the stochastic environment, the real signal noise $\boldsymbol{\omega}^r(t)$ is characterized by the covariance matrix
\begin{equation}\label{eq:matriz_ruido}
\mathbf{\boldsymbol{\Gamma}}_{\boldsymbol{\omega}^r}(t,t)=\begin{bmatrix}
     0.1|\beta|& 0&0.03&0.01\\
     0& 0.1|\beta| & 0.01& -0.03\\
     0.03&0.01&0.1&0\\
     0.01&-0.03&0&0.1
 \end{bmatrix}
\end{equation}
 with $\beta>0$.
Furthermore, the additive measurement noise is defined to rigorously account for both autocorrelation and cross-correlation effects among the noise processes as $\boldsymbol{\upsilon}^{(i)}(t)= \mathrm{a}_i\boldsymbol{\omega}(t) +\mathrm{b}_i\boldsymbol{\omega}(t-1)+\mathbf{u}^{(i)}(t)$, where the auxiliary noise $\mathbf{u}^{(i)}(t)$ and the deception attack noise $\boldsymbol{\xi}^{(i)}(t)$ follow the diagonal covariance matrices $\mathbf{\boldsymbol{\Gamma}}_{\mathbf{u}^{(i)^r}}(t,t)=\text{diag}(\mathrm{c}_i|\beta|,\mathrm{c}_i|\beta|,\mathrm{c}_i,\mathrm{c}_i)$ and $\mathbf{\boldsymbol{\Gamma}}_{\boldsymbol{\xi}^{(i)^r}}(t,t)=\text{diag}(\mathrm{d}_i|\beta|,\mathrm{d}_i|\beta|,\mathrm{d}_i,\mathrm{d}_i)$, respectively. Specifically, the coefficients for each sensor $i=1, 2,\dots, N$ are given by the expressions: $\mathrm{a}_i=0.2+0.1(i-1)$, $\mathrm{b}_i=0.1+0.2(i-1)$, $\mathrm{c}_i = 15 + 5(i - 1)$, and $\mathrm{d}_i=10+2 (i-1)$. These parameters are selected to ensure that the required first-order properness conditions are satisfied. 

Additionally, the measurement uncertainty is characterized by independent random variables $\lambda_{l \nu}^{(i)}(t)$, which model the channel fading effects. To evaluate the robustness of the estimator in a realistic heterogeneous scenario, the sensor network is considered to be composed of four common types of sensors: 
\begin{enumerate}
 \item \textit{Bernoulli-type sensors} that represent intermittent packet dropouts typical in congested wireless networks \cite{DAI2024105692}. Here, $\lambda_{l \nu}^{(i)}(t)$ follows a Bernoulli distribution with a known success probability $p_{\lambda}^{(i)}= P[\lambda_{l \nu}^{(i)}(t) = 1]$ where $ p_{\lambda}^{(i)} (t)= \E[\lambda_{l \nu}^{(i)}(t)]=\mu^{(i)}(t)$.
 \item \textit{Discrete-type sensors} that model quantized power levels in multi-state digital protocols \cite{9760103}. In this case, $\lambda_{l \nu}^{(i)}(t)$ assumes values from the discrete set $\{0, 0.5, 1\}$ with associated probabilities for each fading level, defined as $P[\lambda_{l \nu}^{(i)}(t) = 0] = p_1^{(i)}$, $P[\lambda_{l \nu}^{(i)}(t) = 0.5] = p_2^{(i)}$, and $P[\lambda_{l \nu}^{(i)}(t) = 1] = p_3^{(i)}$, such that $\sum_{k=1}^3 p_k^{(i)} = 1$.
 \item \textit{Uniform-type sensors} which can be employed for environments with bounded signal fluctuations, such as localized industrial processes \cite{s20226445}. The variable $\lambda_{l \nu}^{(i)}(t)$ is uniformly distributed over a known interval $[a, b] \subseteq [0, 1]$. 
 \item \textit{Gaussian-type sensors} that model signal degradation induced by environmental fluctuations, shadowing, and physical obstructions (e.g., walls, machinery, or terrain) in indoor and urban environments \cite{9380542}. 
 In this scenario, $\lambda_{l \nu}^{(i)}(t)$ follows a truncated Gaussian distribution over the interval $[0,1]$  with known mean $\mu^{(i)}$ and variance $\sigma^{(i)^2}$.
\end{enumerate}

To evaluate the performance and robustness of the proposed filtering algorithms, assume a heterogeneous sensor network composed equally of the four sensor types described above (i.e., Bernoulli, discrete, uniform, and Gaussian).

To analyze the system performance under different fading conditions, eleven independent evaluation scenarios (denoted as Case 1 to Case 11) are established in Table \ref{tab:distributions_parameters}. In each case, the fading mean coincides across all distribution types ($\mu^{(i)} \in \{0, 0.1, \dots, 1\}$), allowing a systematic study of the algorithm's behavior as a function of the fading mean. Although the mean is the same across scenarios, the variances differ depending on the mathematical nature of each sensor's distribution, ensuring a heterogeneous and realistic environment.
\begin{table}[htbp]
\centering
\caption{Parametric profiles of the sensor distributions and the resulting fading mean for each scenario.}
\label{tab:distributions_parameters}
\resizebox{\textwidth}{!}{%
\begin{tabular}{cccccc}
\toprule
\textbf{Setting} & \textbf{Bernoulli} ($p_\lambda^{(i)}$) & \textbf{Discrete} ($p_1^{(i)}, p_2^{(i)}, p_3^{(i)}$) & \textbf{Uniform} $[a, b]$ & \textbf{Gaussian} ($\mu^{(i)}, \sigma^{(i)}$) & $\mu^{(i)}$ \\
\midrule
Case 1 & $0$ & $1, 0, 0$ & $[0, 0]$ & $0, 0$ & 0 \\
Case 2 & $0.1$ & $0.85, 0.10, 0.05$ & $[0, 0.2]$ & $0.1, 0.01$ & 0.1 \\
Case 3 & $0.2$ & $0.70, 0.20, 0.10$ & $[0.1, 0.3]$ & $0.2, 0.01$ & 0.2 \\
Case 4 & $0.3$ & $0.55, 0.30, 0.15$ & $[0.2, 0.4]$ & $0.3, 0.01$ & 0.3 \\
Case 5 & $0.4$ & $0.40, 0.40, 0.20$ & $[0.1, 0.7]$ & $0.4, 0.01$ & 0.4 \\
Case 6 & $0.5$ & $0.30, 0.40, 0.30$ & $[0.2, 0.8]$ & $0.5, 0.01$ & 0.5 \\
Case 7 & $0.6$ & $0.20, 0.40, 0.40$ & $[0.4, 0.8]$ & $0.6, 0.01$ & 0.6 \\
Case 8 & $0.7$ & $0.10, 0.40, 0.50$ & $[0.5, 0.9]$ & $0.7, 0.01$ & 0.7 \\
Case 9 & $0.8$ & $0.10, 0.20, 0.70$ & $[0.7, 0.9]$ & $0.8, 0.01$ & 0.8 \\
Case 10 & $0.9$ & $0.05, 0.10, 0.85$ & $[0.8, 1]$ & $0.9, 0.01$ & 0.9 \\
Case 11 & $1$ & $0, 0, 1$ & $[1, 1]$ & $1, 0$ & 1 \\
\bottomrule
\end{tabular}%
}
\end{table}
Throughout this section, all simulations are conducted over $50$ iterations with $\beta=3$. 

\begin{figure}[htbp]
\centering

     \begin{subfigure}[b]{0.48\textwidth}
         \centering
         \includegraphics[width=\textwidth]{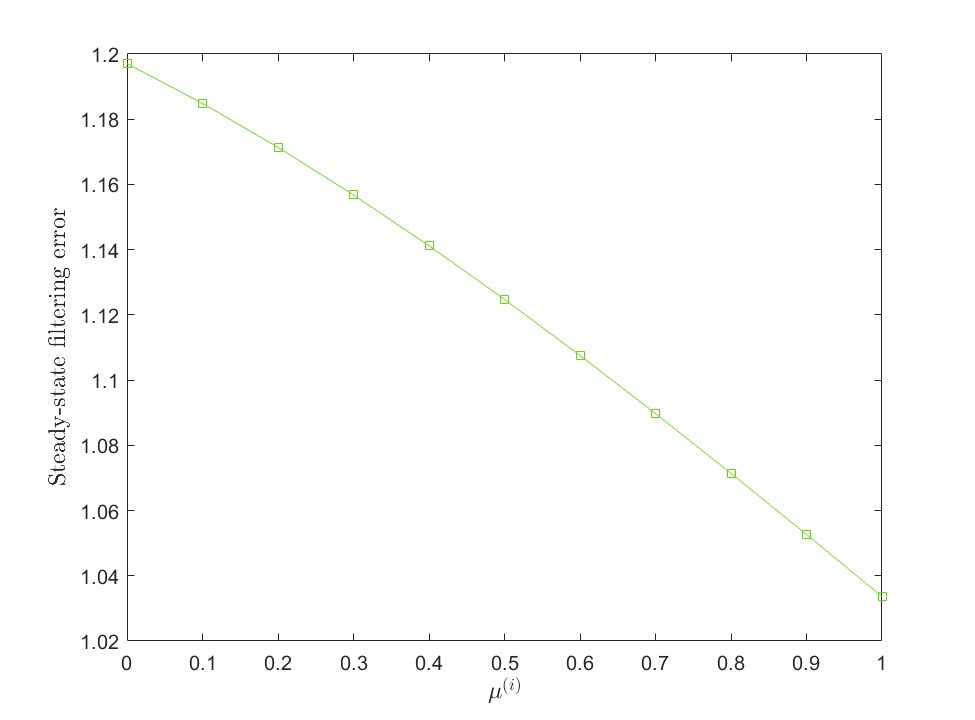}
         \caption{Variation of fading mean.}
         \label{fig:1a}
     \end{subfigure}
     \hfill
     \begin{subfigure}[b]{0.48\textwidth}
         \centering
         \includegraphics[width=\textwidth]{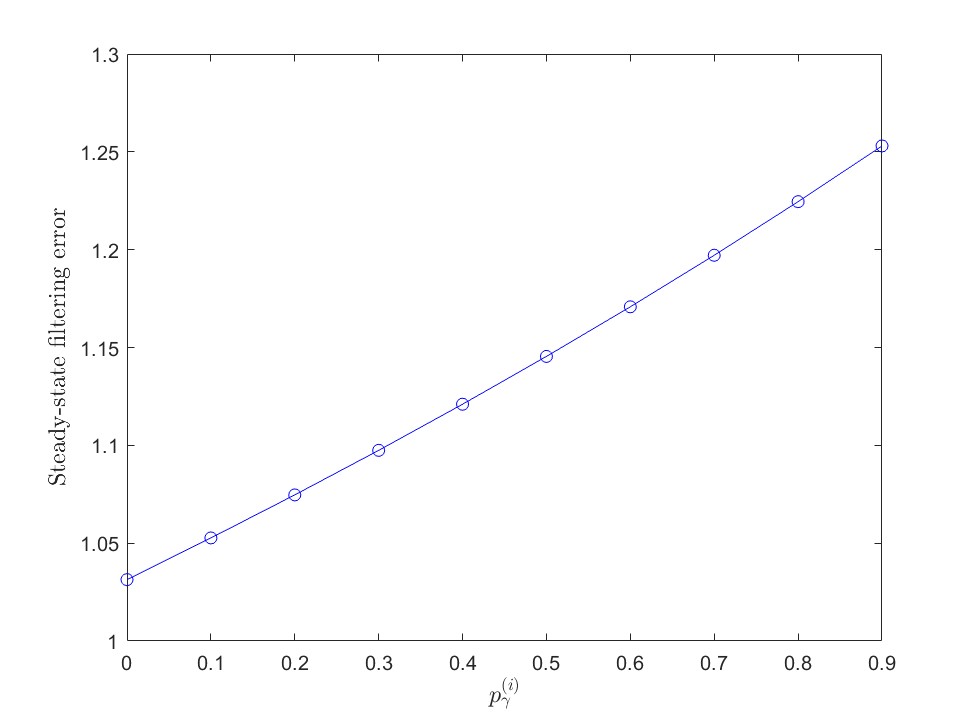}
         \caption{Variation of DoS attack probability.}
         \label{fig:1b}
     \end{subfigure}
     \\ \vspace{0.4cm} 

     \begin{subfigure}[b]{0.48\textwidth}
         \centering
         \includegraphics[width=\textwidth]{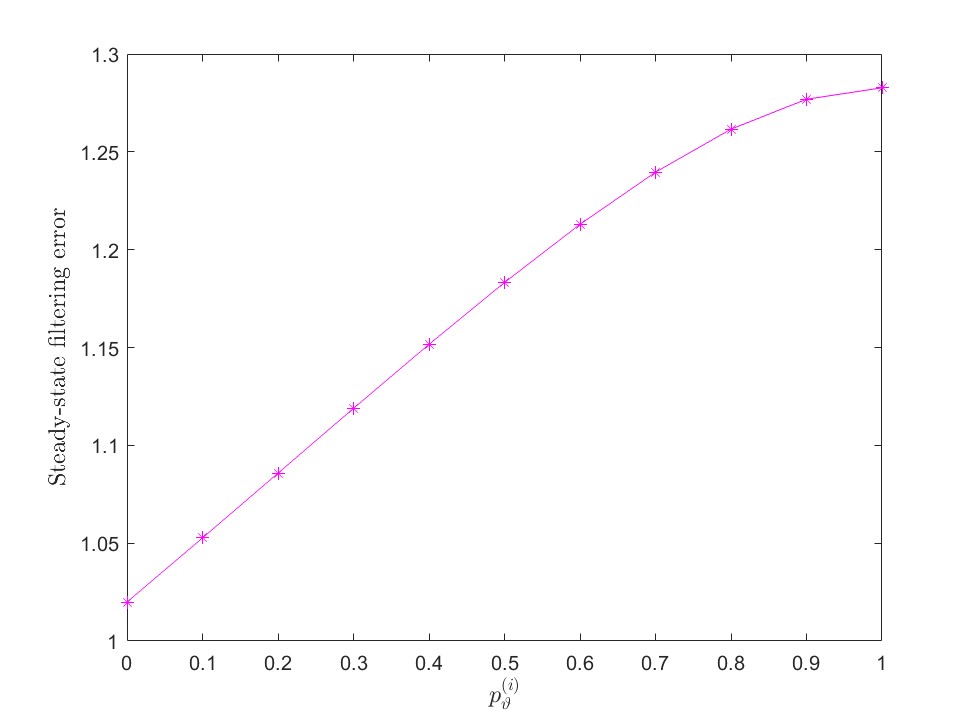}
         \caption{Variation of deception attack probability.}
         \label{fig:1c}
     \end{subfigure}

\caption{Sensitivity analysis of the steady-state $P^{1}_{3}$-proper filtering errors under individual parameter variations.}
\label{fig:1_completa}
\end{figure}

Firstly, Fig.~\ref{fig:1_completa} analyzes the sensitivity of the proposed SFF estimator under each individual phenomenon. This figure consists of three subfigures, all illustrating the steady-state filtering errors (achieved in approximately 50 iterations) in a heterogeneous network of 12 sensors.
Specifically, Fig.~\ref{fig:1a} evaluates the performance when the sensor distributions are configured from the different settings of Table~\ref{tab:distributions_parameters} (resulting in a fading mean $\mu^{(i)}$ ranging from 0 to 1),
with attack probabilities $p_\gamma^{(i)} = p_\vartheta^{(i)} = 0.1$. This subfigure reveals that the steady-state filtering errors decrease as the fading mean parameter increases. This behavior occurs because a higher expected value of the fading variable implies less severe attenuation of the communication channels. This yields more reliable data measurements and, consequently, more accurate state estimations.
Concurrently, Figs.~\ref{fig:1b} and \ref{fig:1c} examine the impact of varying the DoS attack probability $p_\gamma^{(i)}$ and the deception attack probability $p_\vartheta^{(i)}$, respectively, from 0 to 1. For these two analyses, the fading distributions of the sensors are configured according to Case 10 in Table~\ref{tab:distributions_parameters} (yielding $\mu^{(i)} = 0.9$), with the remaining attack probability set to 0.1. 
In both cases, the filtering errors decrease as the corresponding attack probability diminishes. As expected, a lower attack probability inherently minimizes data corruption and measurement loss within the fusion process by ensuring that the network uses more reliable data, resulting in significantly better estimates and lower filtering errors.

\begin{figure}[htbp]
\centering

     \begin{subfigure}[b]{0.48\textwidth}
         \centering
         \includegraphics[width=\textwidth]{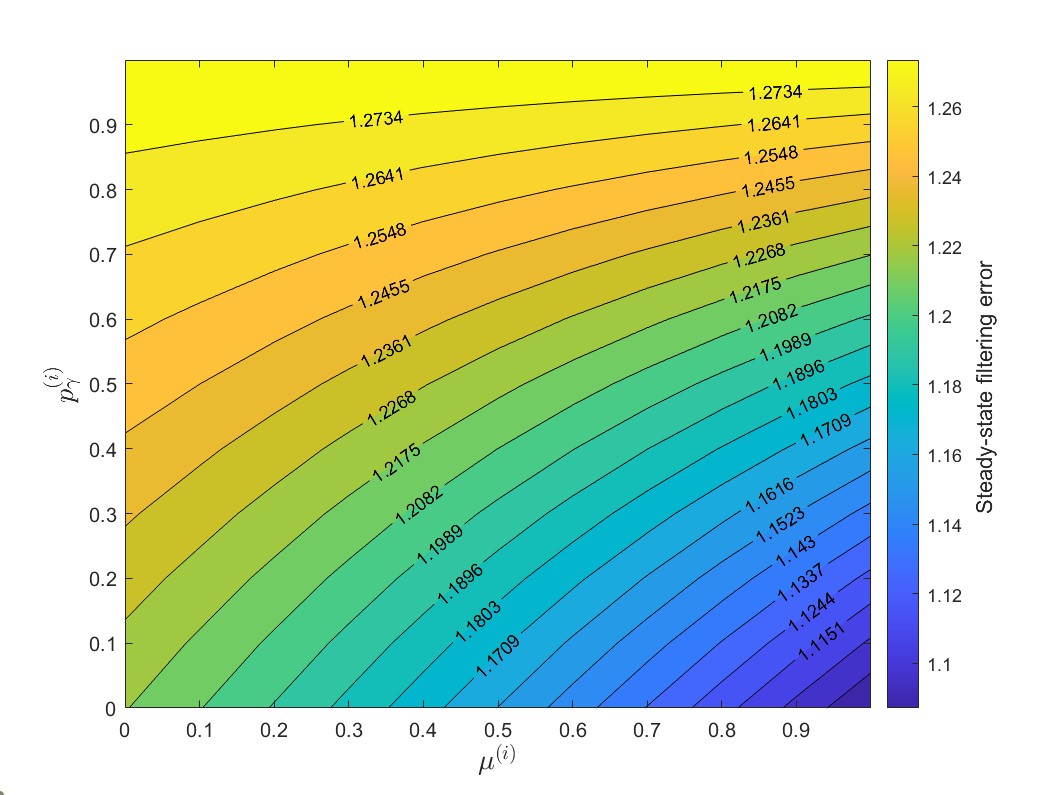}
         \caption{Fading and DoS attack.}
         \label{fig:2a}
     \end{subfigure}
     \hfill
     \begin{subfigure}[b]{0.48\textwidth}
         \centering
         \includegraphics[width=\textwidth]{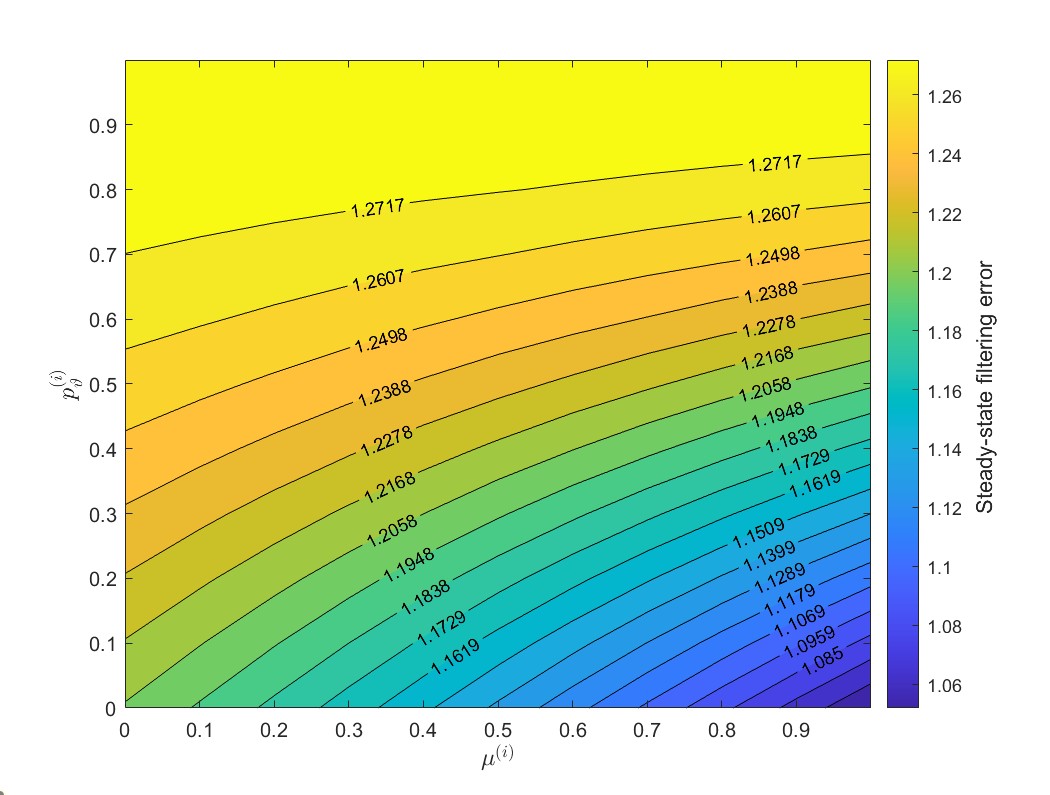}
         \caption{Fading and deception attack.}
         \label{fig:2b}
     \end{subfigure}
     \\ \vspace{0.5cm} 

     \begin{subfigure}[b]{0.48\textwidth}
         \centering
         \includegraphics[width=\textwidth]{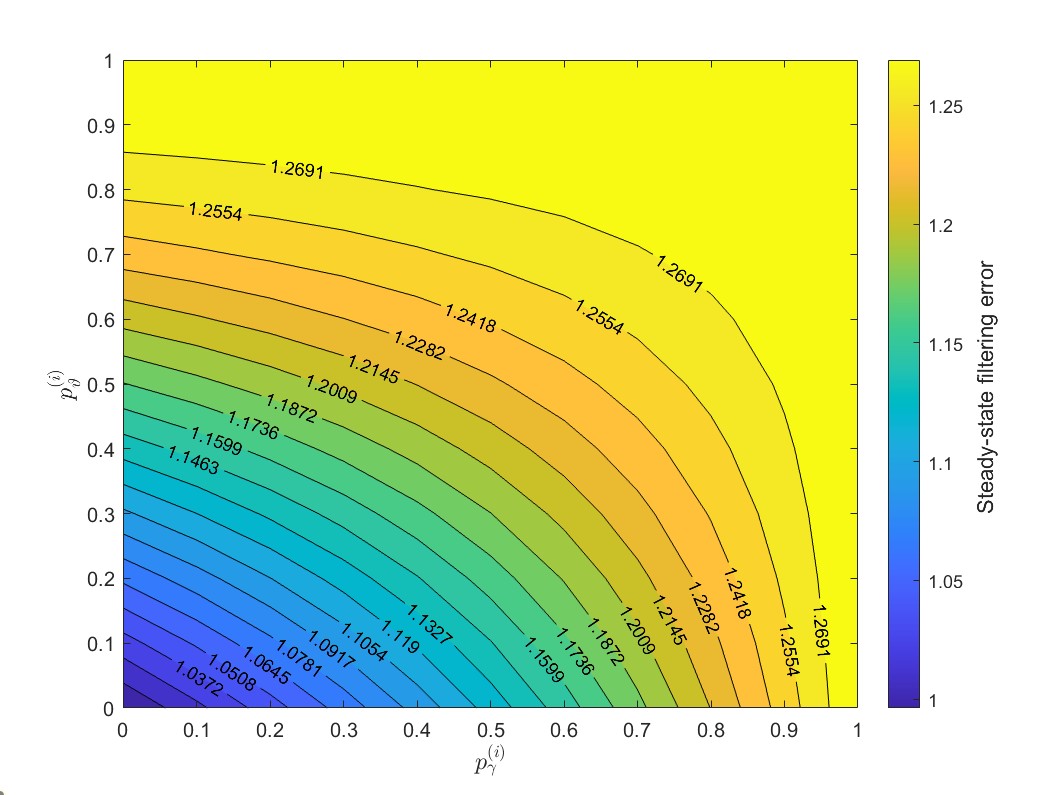}
         \caption{Mixed adversarial attacks.}
         \label{fig:2c}
     \end{subfigure}

\caption{Steady-state $P^{1}_{3}$-proper filtering errors performance under the combined effect of simultaneous phenomena.}
\label{fig:2_completa}
\end{figure}

Furthermore, Fig.~\ref{fig:2_completa} evaluates the joint impact of simultaneous phenomena on the proposed sequential estimators using contour heatmaps. The $X$ and $Y$ axes represent the varying parameters and the contour lines indicate the steady-state filtering error values (attained at approximately 50 iterations) across a heterogeneous network of 12 sensors. Specifically, Fig.~\ref{fig:2a} analyzes the interplay between the fading mean parameter $\mu^{(i)}$ (configured from the different settings of Table~\ref{tab:distributions_parameters}) and the DoS attack probability $p_\gamma^{(i)}$, with $p_\vartheta^{(i)}=0.3$; Fig.~\ref{fig:2b} illustrates the combined effect of the fading mean $\mu^{(i)}$ (configured from the different settings of Table~\ref{tab:distributions_parameters}) and the deception attack probability $p_\vartheta^{(i)}$, with $p_\gamma^{(i)}=0.3$; and Fig. \ref{fig:2c} examines the simultaneous variation of both attack probabilities, $p_\gamma^{(i)}$ and $p_\vartheta^{(i)}$, with $\mu^{(i)}=0.9$ (configured according to Case 10 in Table~\ref{tab:distributions_parameters}).

In general, the heatmaps show that steady-state filtering errors decrease as the fading mean parameter increases and attack probabilities decrease. This behavior confirms that a higher expectation of the fading variable coupled with a lower incidence of cyber-attacks inherently maximizes the integration of reliable data measurements within the estimation process, resulting in more accurate state estimates. Crucially, as shown in Fig.~\ref{fig:2c}, the contour lines reveal that the maximum filtering error levels are reached with a lower probability on the vertical axis ($p_\vartheta^{(i)}$) than on the horizontal axis ($p_\gamma^{(i)}$). This behavior demonstrates that the proposed sequential estimators are more sensitive to deception attacks than to DoS phenomena. This is because the active injection of falsified data has a more severe impact than the data omission induced by DoS attacks, which is compensated for by the state predictor.

\begin{figure}[htbp]
\centering
\includegraphics[width=.9\textwidth]{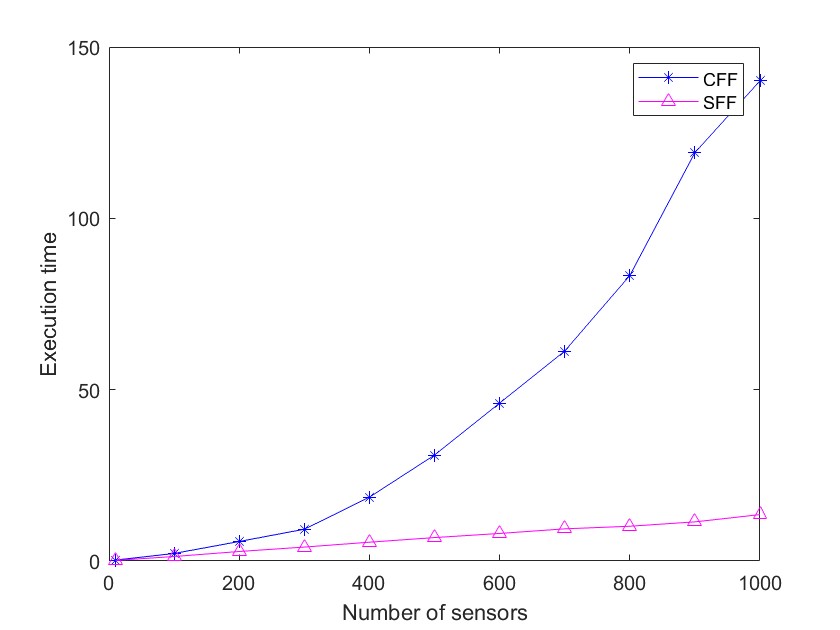}
\caption{Average execution time (in seconds) of the ${P}^{1}_{3}$-proper CFF and SFF algorithm.}
\label{fig3}
\end{figure}

Next, Fig.~\ref{fig3} illustrates the average execution times (in seconds) of the proposed $\beta$-quaternion CFF and SFF algorithms under first-order properness conditions, for up to 1000 sensors. These times were obtained over five independent simulation trials for each number of sensors. As can be seen, the SFF algorithm requires less computation time than the CFF algorithm for any number of sensors. For example, with 1000 sensors, the CFF algorithm is approximately $10.35$ times slower than the SFF algorithm. Furthermore, as the number of sensors increases, the gap between their execution times widens, demonstrating that SFF is significantly more computationally efficient.

\begin{figure}[htbp]
\centering
\includegraphics[width=.9\textwidth]{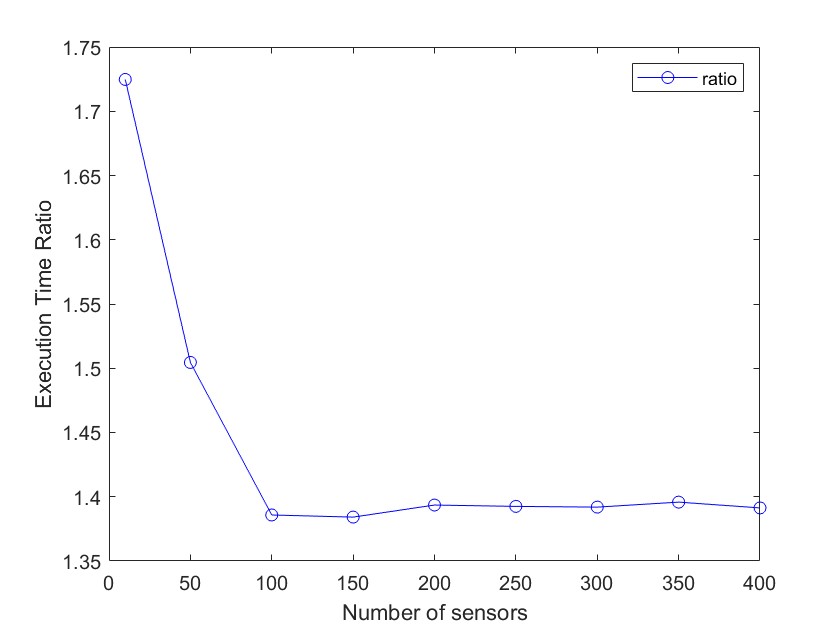}
\caption{Execution time ratio between WL and ${P}^{1}_{3}$-proper processing.}
\label{fig4}
\end{figure}

Finally, Fig.~\ref{fig4} compares the computational times of the WL processing versus the proposed ${P}^1_{3}$-proper processing. Specifically, it displays the execution time ratio ($\text{ratio} = \text{WL time} / {P}^1_{3}\text{-proper time}$) across each iteration as the number of sensors varies from $10$ to $400$. As observed, the ratios are strictly greater than $1$ for any number of sensors, reflecting that the WL implementation time is always higher than the proposed SFF algorithm. For instance, with $400$ sensors, the WL execution time is approximately $1.39$ times that of the proposed ${P}^1_{3}$-proper SFF processing. In conclusion, these results reflect a significant computational saving when employing the proposed methodology.

\subsection{Example 2: Practical Application}
To demonstrate the practical applicability of the proposed $\beta$-quaternion SFF and CFF estimators, a discrete-time dynamic framework derived from the general equation of motion is considered. Within this framework, the objective is twofold: first, to graphically demonstrate that the SFF and CFF produce identical results; and second, to illustrate how the proposed $\beta$-quaternion processing provides better results than those obtained with conventional quaternion processing under properness conditions. 

Consider the system state vector is defined as $\mathbf{x}(t) = [\phi(t), \psi(t)]^\texttt{T}$, where $\phi(t)$ represents the physical variable under study and $\psi(t)$ denotes its rate of change. The state-space dynamics are governed by:
\begin{equation*}
\mathbf{x}(t + 1) = 
\begin{pmatrix} 
1 & \Delta T \\ 
0 & 1 
\end{pmatrix} 
\mathbf{x}(t) + 
\begin{pmatrix} 
\Delta T^2/2 \\ 
\Delta T 
\end{pmatrix} 
\boldsymbol{\omega}(t), \quad t \geq 0,
\end{equation*}
where $\Delta T = 0.04$ represents the sampling interval, the initial state is set to $\mathbf{x}(0) = \mathbf{0}_{2 \times 1}$, and the input $\boldsymbol{\omega}(t)$ acts as a force or acceleration perturbation. This model is widely utilized in bearings-only and rotation tracking problems \cite{9133493}.

While the signal equation is replaced by the motion model described above, the measurement framework is completed using the equations \eqref{eqobs}, and \eqref{eqobsdisp}. Specifically, the covariance matrix of the real process noise $\boldsymbol{\omega}(t)$ is scaled by a factor of $20$ with respect to the matrix \eqref{eq:matriz_ruido}, i.e., $20 \boldsymbol{\Gamma}_{\boldsymbol{\omega}^r}(t,t)$. Furthermore, the matrices characterizing the measurement noise, deception attack noise, and cross-correlations among the noises, are preserved from the previous scenario. For this scenario, an architecture comprising two sensors ($i=1,2$) is considered. 
To ensure a realistic framework, the statistical parameters for the fading channels and external attacks are selected in accordance with established literature benchmarks \cite{10891136, YIN20221}. Accordingly, both sensors are assumed to follow a Gaussian fading distribution truncated to the interval $[0,1]$, with $\mu_l^{(1)}=0.99$, $\mu_l^{(2)}=0.98$, for $l=1,2$, and $\sigma_l^{(i)}=0.01$ for $l=1,2$ and $i=1,2$. Meanwhile, the Bernoulli attack probabilities are fixed as $p^{(1)}_{\gamma l}=0.1$, $p^{(2)}_{\gamma l}=0.2$, and $p^{(1)}_{\vartheta l}=0.1$, $p^{(2)}_{\vartheta l}=0.2$ for $l=1,2$.

\begin{figure}[htbp]
\centering
\includegraphics[width=.9\textwidth]{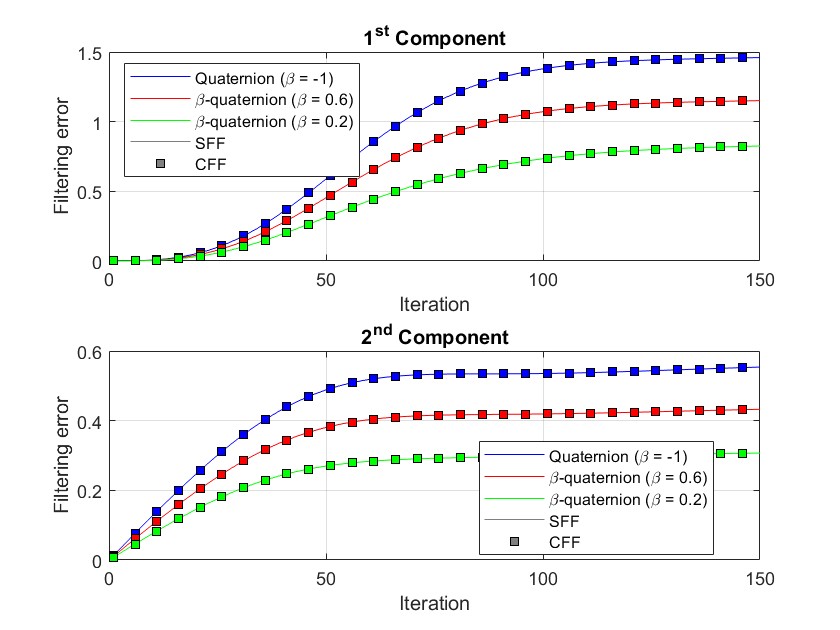}
\caption{SL quaternion and $\beta$-quaternion filtering errors under ${P}^{1}_{\beta}$-properness for the first and second components.}
\label{fig5}
\end{figure}

Fig.~\ref{fig5} illustrates the filtering errors of the proposed ${P}^1_{\beta}$-proper SFF and CFF algorithms (for $\beta = 0.2$ and $\beta = 0.6$) alongside the conventional strictly linear (SL) quaternion counterparts under a heterogeneous network of 12 sensors for the first and second components of the motion equation. In this figure, the trajectories designated by lines correspond to the filtering errors of the SFF approach, while the squares indicate the CFF filtering errors. As expected, the tracking results obtained by both algorithms are identical, leading to perfectly superimposed plots. Furthermore, it can be observed that for both components, the filtering errors are significantly lower for the processing under the ${P}^1_{\beta}$-properness, which translates into more accurate state estimations. It should be emphasized that this behavior is not generalized for all configurations; although for these specific values of $\beta$, the ${P}^1_{\beta}$-proper processing demonstrates a superior estimation performance compared to the SL quaternion counterpart under identical conditions.

 \section{Conclusion}
This paper addresses the problem of multisensor fusion estimation in the presence of fading measurements that are susceptible to mixed adversary attacks. Within the framework of $\beta$-quaternion algebra, a CFF estimator and a SFF estimator have been developed.
The proposed formulation considers a more realistic modeling framework that accounts for the autocorrelation of both signal and measurement noises, as well as their cross-correlations at the same and previous time instants.

Under the first-order properness conditions of $\beta$-quaternion algebra, CFF and SFF algorithms are derived that reduce the problem dimension by a factor of four, resulting in significant computational savings. Furthermore, the obtained solutions are equivalent to their real-valued or WL counterparts but are more computationally efficient.
Additionally, the SFF estimator has been analytically shown to be optimal due to its equivalence with the CFF estimator.

Simulation results validate the performance of the SFF estimator under varying levels of uncertainty and adverse conditions. 
Furthermore, the computational advantages of the proposed SFF estimator are also highlighted, showing significantly shorter execution times compared to WL implementations.

Finally, by evaluating a realistic and practical scenario based on a kinematic motion model, the superiority of $\beta$-quaternion algebra over other known algebraic frameworks, such as Hamilton quaternion formulations (case $\beta=-1$), is demonstrated.
It is worth noting that a statistical test is available to identify the most suitable $\beta$ parameter that guarantees compliance with the suitability conditions. This statistical tool allows for the selection of the optimal algebra within the $\beta$-quaternion family, thus ensuring maximum computational savings and the practical viability of the proposed fusion filter framework in demanding multisensor applications.

%
%


\bibliographystyle{elsarticle-num}

\bibliography{biblio}

\appendix
\section{Proof of Theorem \ref{teo3} }
\setcounter{equation}{0}
\numberwithin{equation}{section}
\label{appendixA}

The filter $\hat{\bar{\mathbf{x}}}_c(t|t)$ of the augmented signal $\bar{\mathbf{x}}(t)$ is described as
\begin{equation}\label{filtroaumentado}
\hat{\bar{\mathbf{x}}}_c(t|t)=
\hat{\bar{\mathbf{x}}}_c(t|t-1)+\bar{\boldsymbol{\Theta}}(t)\boldsymbol{\Omega}^{-1}(t)\boldsymbol{\epsilon}(t)
\end{equation}
where $\bar{\boldsymbol{\Theta}}(t)=\boldsymbol{\Gamma}^{\beta}_{\bar{\mathbf{x}}{\boldsymbol{\epsilon}}}(t)$ and $\boldsymbol{\Omega}(t)=\boldsymbol{\Gamma}^{\beta}_{{\boldsymbol{\epsilon}}}(t)$.
Then, under first-order properness conditions, \eqref{filter theorem} is derived.

From \eqref{eqestadoaug2}, the predictor $\hat{\bar{\mathbf{x}}}_c(t+1|t)$ can be written as follows 
\begin{equation*}
\hat{\bar{\mathbf{x}}}_c(t+1|t)=\sum_{s=1}^{t}\boldsymbol{\Gamma}^{\beta}_{\bar{\mathbf{x}}{\boldsymbol{\epsilon}}}(t+1,s)\boldsymbol{\Gamma}^{\beta^{-1}}_{{\boldsymbol{\epsilon}}}(s){\boldsymbol{\epsilon}}(s)=\bar{\boldsymbol{\Phi}}(t)\sum_{s=1}^{t}\boldsymbol{\Gamma}^{\beta}_{\bar{\mathbf{x}}{\boldsymbol{\epsilon}}}(t,s)\boldsymbol{\Gamma}^{\beta^{-1}}_{{\boldsymbol{\epsilon}}}(s){\boldsymbol{\epsilon}}(s)+\boldsymbol{\Gamma}^{\beta}_{\bar{\boldsymbol{\omega}}{\boldsymbol{\epsilon}}}(t)\boldsymbol{\Gamma}^{\beta^{-1}}_{{\boldsymbol{\epsilon}}}(t){\boldsymbol{\epsilon}}(t),
\end{equation*}
then,
\begin{equation} \label{predictoraug}
\hat{\bar{\mathbf{x}}}_c(t+1|t)=\bar{\boldsymbol{\Phi}}(t)\hat{\bar{\mathbf{x}}}_c(t|t)+{\bar{\mathbf{H}}(t)}{\boldsymbol{\epsilon}}(t),
\end{equation}
with $\bar{\mathbf{H}}(t)=\boldsymbol{\Gamma}^{\beta}_{\bar{\boldsymbol{\omega}}{\boldsymbol{\epsilon}}}(t)\boldsymbol{\Omega}^{{-1}}(t)$, $\boldsymbol{\Gamma}^{\beta}_{\bar{\boldsymbol{\omega}}{\boldsymbol{\epsilon}}}(t)=\bar{\mathbf{S}}(t)\bar{\boldsymbol{\Pi}}^{\vec{\boldsymbol{\zeta}}}(t)$, for $\bar{\mathbf{S}}(t)=\big[\bar{\mathbf{S}}^{(1)}(t),\dots,\bar{ \mathbf{S}}^{(N)}(t)\big]$. Under first-order properness, \eqref{predictor theorem} is obtained.

Moreover, from \eqref{eqobsdisppropia22}, and considering that within the centralized fusion framework $\vec{\bar{\hat{\mathbf{z}}}}(t|t-1) = \bar{\boldsymbol{\Pi}}^{\vec{\boldsymbol{\lambda}}}(t)\bar{\mathcal{C}}\bar{\hat{\mathbf{x}}}_c(t|t-1)$, the following expression for $\hat{\vec{\mathbf{y}}}(t|t-1)$ is obtained:
\begin{equation*}
\hat{\vec{\mathbf{y}}}(t|t-1)={\boldsymbol{\Pi}}^{\vec{\boldsymbol{\theta}}}(t)\bar{\mathcal{C}}\hat{\bar{\mathbf{x}}}_c(t|t-1)+\boldsymbol{\Pi}^{\vec{\boldsymbol{\gamma}}}(t)\bar{\boldsymbol{\Pi}}^{\vec{\boldsymbol{\lambda}}}(t)\bar{\mathcal{C}}\bar{\hat{\mathbf{x}}}_c(t|t-1),
\end{equation*}
so, the innovations are 
\begin{equation}\label{innoaug}
{\boldsymbol{\epsilon}}(t)=\vec{\mathbf{y}}(t)-\boldsymbol{\Pi}^{\vec{\boldsymbol{\theta}}}(t)\bar{\mathcal{C}}\hat{\bar{\mathbf{x}}}_c(t|t-1)-\boldsymbol{\Pi}^{\vec{\boldsymbol{\gamma}}}(t)\bar{\boldsymbol{\Pi}}^{\vec{\boldsymbol{\lambda}}}(t)\bar{\mathcal{C}}\bar{\hat{\mathbf{x}}}_c(t|t-1).
\end{equation}
Under first-order properness, \eqref{mu theorem} is determined.

It is now necessary to derive the recursive formulas to calculate the expression for the gain operator $\bar{\boldsymbol{\Theta}}(t)\boldsymbol{\Omega}^{{-1}}(t)$ of \eqref{filtroaumentado}. To this end, the innovations \eqref{innoaug} are considered in the following equivalent form:
\begin{equation}\label{innoequivalente}
\boldsymbol{\epsilon}(t)=\Delta{\mathcal{D}}^{\vec{\boldsymbol{\theta}}}(t)\bar{\mathcal{C}}\bar{\mathbf{x}}(t)+{\mathcal{D}}^{\vec{\boldsymbol{\zeta}}}(t)\vec{\bar{\boldsymbol{\upsilon}}}(t)+{\mathcal{D}}^{\vec{\boldsymbol{\chi}}}(t)\vec{\bar{\boldsymbol{\xi}}}(t)+\Delta\mathcal{D}^{\vec{\boldsymbol{\gamma}}}(t)\bar{\boldsymbol{\Pi}}^{\vec{\lambda}}(t)\bar{\mathcal{C}}\bar{\hat{\mathbf{x}}}_c(t|t-1)+\boldsymbol{\Pi}^{\vec{\boldsymbol{\theta}}}(t)\bar{\mathcal{C}}\tilde{\bar{\mathbf{x}}}_c(t|t-1)
\end{equation}
where $\Delta{\mathcal{D}}^{\vec{\alpha}}(t)={\mathcal{D}}^{\vec{\alpha}}(t)-\E[{\mathcal{D}}^{\vec{\alpha}}(t)]$ and $\tilde{\bar{\mathbf{x}}}_c(t|t-1)$ is the prediction error of the augmented signal, which is defined as $\tilde{\bar{\mathbf{x}}}_c(t|t-1)=\bar{\mathbf{x}}(t)-\hat{\bar{\mathbf{x}}}_c(t|t-1)$.
From \eqref{innoequivalente}, the matrix $\bar{\boldsymbol{\Theta}}(t)$ can be calculated as follows:
\begin{equation*}
\bar{\boldsymbol{\Theta}}(t)=
\boldsymbol{\Gamma}^{\beta}_{\bar{\mathbf{x}}\tilde{\bar{\mathbf{x}}}}(t,t|t-1)\bar{\mathcal{C}}^{\texttt{T}}\boldsymbol{\Pi}^{\vec{\boldsymbol{\theta}}^{{\texttt{T}}}}(t)+\boldsymbol{\Gamma}^{\beta}_{\bar{\mathbf{x}}\vec{\bar{\boldsymbol{\upsilon}}}}(t)\boldsymbol{\Pi}^{\vec{\boldsymbol{\zeta}}^{{\texttt{T}}}}(t)=\bar{\mathbf{P}}_c(t|t-1)\bar{\mathcal{C}}^{\texttt{T}}\boldsymbol{\Pi}^{\vec{\boldsymbol{\theta}}^{{\texttt{T}}}}(t)+\bar{\mathbf{T}}(t-1)\boldsymbol{\Pi}^{\vec{\boldsymbol{\zeta}}^{{\texttt{T}}}}(t)
\end{equation*}
with $\bar{\mathbf{T}}(t)=\big[\bar{\mathbf{T}}^{(1)}(t),\dots,\bar{ \mathbf{T}}^{(N)}(t)\big]$. 
Under first-order properness conditions, \eqref{Theta theorem} is derived.

In order to devise the expression for $\boldsymbol{\Omega}(t)$, we obtained that, from \eqref{innoequivalente}:
\begin{align}\label{ome}
\boldsymbol{\Omega}(t)&= \E\left[\Delta{\mathcal{D}}^{\vec{\boldsymbol{{\theta}}}}(t)\bar{\mathcal{C}}\bar{\mathbf{x}}(t)\bar{\mathbf{x}}^{\texttt{H}_{\rho}}(t)\bar{\mathcal{C}}^{\texttt{T}}\Delta{\mathcal{D}}^{\boldsymbol{\vec{\theta}}^{{{\texttt{H}}_{\rho}}}}(t)\right]+\E\left[\Delta{\mathcal{D}}^{\vec{\boldsymbol{{\theta}}}}(t)\bar{\mathcal{C}}\bar{\mathbf{x}}(t)\bar{\hat{\mathbf{x}}}_c^{{\texttt{H}_{\rho}}}(t|t-1)\bar{\boldsymbol{\Pi}}^{\vec{\boldsymbol{\lambda}}}(t)\Delta{\mathcal{D}}^{\vec{\boldsymbol{\gamma}}^{{\texttt{H}_{\rho}}}}(t)\right]\nonumber\\&+\E\left[\Delta{\mathcal{D}}^{\vec{\boldsymbol{\theta}}}(t)\bar{\mathcal{C}}\bar{\mathbf{x}}(t)\vec{\bar{{\boldsymbol{\upsilon}}}}^{{\texttt{H}_{\rho}}}(t){\mathcal{D}}^{\vec{\boldsymbol{\zeta}}^{{\texttt{H}_{\rho}}}}(t)\right]+\E\left[{\mathcal{D}}^{\vec{\boldsymbol{\zeta}}}(t)\vec{\bar{\boldsymbol{\upsilon}}}(t)\bar{\mathbf{x}}^{\texttt{H}_{\rho}}(t)\bar{\mathcal{C}}^{\texttt{T}}\Delta{\mathcal{D}}^{\vec{\boldsymbol{\theta}}^{{{\texttt{H}}_{\rho}}}}(t)\right]\nonumber\\&+\E\left[{\mathcal{D}}^{\vec{\boldsymbol{\zeta}}}(t)\vec{\bar{\boldsymbol{\upsilon}}}(t)\vec{\bar{{\boldsymbol{\upsilon}}}}^{{\texttt{H}_{\rho}}}(t){\mathcal{D}}^{\vec{\boldsymbol{\zeta}}^{{\texttt{H}_{\rho}}}}(t)\right]+\E\left[{\mathcal{D}}^{\vec{\boldsymbol{\chi}}}(t)\vec{\bar{\boldsymbol{\xi}}}(t)\vec{\bar{{\boldsymbol{\xi}}}}^{{\texttt{H}_{\rho}}}(t){\mathcal{D}}^{)\vec{\boldsymbol{\chi}}^{{\texttt{H}_{\rho}}}}(t)\right]\nonumber\\&+\E\left[\Delta{\mathcal{D}}^{\vec{\boldsymbol{\gamma}}}(t)\bar{\boldsymbol{\Pi}}^{\vec{\boldsymbol{\lambda}}}(t)\bar{\hat{\mathbf{x}}}_c(t|t-1)\bar{\mathbf{x}}^{\texttt{H}_{\rho}}(t)\bar{\mathcal{C}}^{\texttt{T}}\Delta{\mathcal{D}}^{\vec{\boldsymbol{\theta}}^{{{\texttt{H}}_{\rho}}}}(t)\right]\nonumber\\&
+\E\left[\Delta{\mathcal{D}}^{\vec{\boldsymbol{\gamma}}}(t)\bar{\boldsymbol{\Pi}}^{\vec{\boldsymbol{\lambda}}}(t)\bar{\hat{\mathbf{x}}}_c(t|t-1)\bar{\hat{\mathbf{x}}}_c^{\texttt{H}_{\rho}}(t|t-1)\bar{\boldsymbol{\Pi}}^{\vec{\boldsymbol{\lambda}}}(t)\Delta{\mathcal{D}}^{\vec{\boldsymbol{\gamma}}^{{\texttt{H}_{\rho}}}}(t)\right]\nonumber\\&+\boldsymbol{\Pi}^{\vec{\boldsymbol{\theta}}}(t)\bar{\mathcal{C}}\boldsymbol{\Gamma}_{\tilde{\bar{\mathbf{x}}}_c}^{\beta}(t|t-1)\bar{\mathcal{C}}^{\texttt{T}}\boldsymbol{\Pi}^{\vec{\boldsymbol{\theta}}^{{\texttt{T}}}}(t)+\boldsymbol{\Pi}^{\vec{\boldsymbol{\theta}}}(t)\bar{\mathcal{C}}\boldsymbol{\Gamma}_{\tilde{\bar{\mathbf{x}}}_c\vec{\bar{\boldsymbol{\upsilon}}}}^{\beta}(t|t-1,t)\boldsymbol{\Pi}^{\vec{\boldsymbol{\zeta}}^{{\texttt{T}}}}(t)\nonumber\\&+\boldsymbol{\Pi}^{\vec{\boldsymbol{\zeta}}}(t)\boldsymbol{\Gamma}_{\vec{\bar{\boldsymbol{\upsilon}}}\tilde{\bar{\mathbf{x}}}_c}^{\beta}(t,t|t-1)\bar{\mathcal{C}}^{\texttt{T}}\boldsymbol{\Pi}^{\vec{\boldsymbol{\theta}}^{{\texttt{T}}}}(t)
\end{align}
where it has been used that $\bar{\boldsymbol{\upsilon}}(t)$ is orthogonal to $\bar{\hat{\mathbf{x}}}_c(t|t-1)$.

Note that 
$\boldsymbol{\Gamma}_{{\mathbf{x}}{\hat{\mathbf{x}}}_c}^{\beta}(t,t|t-1)=\boldsymbol{\Gamma}_{{\hat{\mathbf{x}}}_c}^{\beta}(t|t-1)$.
From \eqref{ome}, using the properties of the Hadamard product and first-order properness, \eqref{Omega theorem} is obtained.

In addition, the filtering error, defined as $\tilde{\bar{\mathbf{x}}}(t|t)=\bar{\mathbf{x}}(t)-\hat{\bar{\mathbf{x}}}(t|t)$, can be obtained using \eqref{filtroaumentado} as follows:
\begin{equation}\label{error filaug}
\tilde{\bar{\mathbf{x}}}_c(t|t)=\tilde{\bar{\mathbf{x}}}_c(t|t-1)-\bar{\boldsymbol{\Theta}}(t)\boldsymbol{\Omega}^{{-1}}(t){\boldsymbol{\epsilon}}(t)
\end{equation}
Similarly, the prediction error $\tilde{\bar{\mathbf{x}}}_c(t+1|t)$ is computed from \eqref{predictoraug} as follows:
\begin{equation*}
\tilde{\bar{\mathbf{x}}}_c(t+1|t)=
\bar{\boldsymbol{\Phi}}(t)\tilde{\bar{\mathbf{x}}}_c(t|t)+\bar{\boldsymbol{\omega}}(t)-\bar{\mathbf{H}}(t)\boldsymbol{\epsilon}(t).
\end{equation*}

Finally, from \eqref{error filaug} and using that $\boldsymbol{\Gamma}_{\tilde{\bar{\mathbf{x}}}_c\boldsymbol{\epsilon}}^{\beta}(t|t-1,t)=\bar{\boldsymbol{\Theta}}(t)$, the filtering error {\it pseudo} covariance matrices $\bar{\mathbf{P}}_c(t|t)=\boldsymbol{\Gamma}^{\beta}_{\tilde{\bar{\mathbf{x}}}_c}(t|t)$ satisfy the following equation
\begin{equation*}
\bar{\mathbf{P}}_c(t|t)=\bar{\mathbf{P}}_c(t|t-1)-\bar{\boldsymbol{\Theta}}(t)\boldsymbol{\Omega}^{{-1}}(t)\bar{\boldsymbol{\Theta}}^{{{\texttt{H}}_{\rho}}}(t)
\end{equation*}
where $\bar{\mathbf{P}}_c(t+1|t)=\boldsymbol{\Gamma}^{\beta}_{\tilde{\bar{\mathbf{x}}}_c}(t+1|t)$. Since $\boldsymbol{\Gamma}^{\beta}_{\bar{\boldsymbol{\omega}}\tilde{\bar{\mathbf{x}}}_c}(t,t|t)=-\bar{\mathbf{H}}(t)\bar{\boldsymbol{\Theta}}^{\texttt{H}_{\rho}}(t)$ and $\boldsymbol{\Gamma}^{\beta}_{\bar{\boldsymbol{\omega}}\boldsymbol{\epsilon}}(t)=\bar{\mathbf{S}}(t)\boldsymbol{\Pi}^{\vec{\boldsymbol{\zeta}}}(t)$, $\bar{\mathbf{P}}_c(t+1|t)$ is given by
\begin{equation*}
\bar{\mathbf{P}}_c(t+1|t)=\bar{\boldsymbol{\Phi}}(t)\bar{\mathbf{P}}_c(t|t)\bar{\boldsymbol{\Phi}}^{\texttt{H}_{\rho}}(t)-\bar{\boldsymbol{\Phi}}(t)\bar{\boldsymbol{\Theta}}(t)\bar{\mathbf{H}}^{{\texttt{H}_{\rho}}}(t)-\bar{\mathbf{H}}(t)\bar{\boldsymbol{\Theta}}^{{\texttt{H}_{\rho}}}(t)\bar{\boldsymbol{\Phi}}^{\texttt{H}_{\rho}}(t)-\bar{\mathbf{H}}(t)\boldsymbol{\Omega}(t)\bar{\mathbf{H}}^{{\texttt{H}_{\rho}}}(t)+\bar{\mathbf{Q}}(t)
\end{equation*}
Finally, from first-order properness, \eqref{P filter theorem} and \eqref{P predictor theorem} are derived.

\section{Proof of Theorem \ref{teo4} }
\label{appendixB}

The sequential filter $\hat{\bar{\mathbf{x}}}_s(t|t)$ is given by $\hat{\bar{\mathbf{x}}}_s(t|t)=\hat{\bar{\mathbf{x}}}^{(N)}(t|t)$ where
\begin{equation}\label{filtroaumentado seq}
\hat{\bar{\mathbf{x}}}^{(i)}(t|t)=\E[\bar{\mathbf{x}}(t)|\mathbf{Y}_i(t)]=\hat{\bar{\mathbf{x}}}^{(i-1)}(t|t)+\bar{\boldsymbol{\Theta}}^{(i)}(t)\boldsymbol{\Omega}^{(i)^{-1}}(t)\boldsymbol{\epsilon}^{(i)}(t).
\end{equation}
where $\bar{\boldsymbol{\Theta}}^{(i)}(t)=\boldsymbol{\Gamma}_{\bar{\mathbf{x}}\boldsymbol{\epsilon}^{(i)}}^{\beta}(t)$ and ${\boldsymbol{\Omega}}^{(i)}(t)=\boldsymbol{\Gamma}_{\boldsymbol{\epsilon}^{(i)}}^{\beta}(t)$.
Under first-order properness conditions, \eqref{sequential filter} is obtained.

The filter errors of each sensor, defined as $\tilde{\bar{\mathbf{x}}}^{(i)}(t|t)=\bar{\mathbf{x}}(t)-\hat{\bar{\mathbf{x}}}^{(i)}(t|t)$, are computed from \eqref{filtroaumentado seq} as follows:
\begin{equation}\label{error x proof}
\tilde{\bar{\mathbf{x}}}^{(i)}(t|t)=\tilde{\bar{\mathbf{x}}}^{(i-1)}(t|t)-\bar{\boldsymbol{\Theta}}^{(i)}(t)\boldsymbol{\Omega}^{(i)^{-1}}(t){\boldsymbol{\epsilon}}^{(i)}(t).
\end{equation}

The innovations $\boldsymbol{\epsilon}^{(i)}(t)$ are defined as $\boldsymbol{\epsilon}^{(i)}(t)=\mathbf{y}^{(i)}(t)-\hat{\mathbf{y}}^{(i|i-1)}(t|t)$, where $\hat{\mathbf{y}}^{(i|i-1)}(t|t)=\E[\mathbf{y}^{(i)}(t)|\mathbf{Y}_{i-1}(t)]$. Specifically, from \eqref{eqobsdisppropia}, and noting that $\bar{\hat{\mathbf{z}}}^{(i)}(t|t-1)=\bar{\boldsymbol{\Pi}}^{\boldsymbol{\lambda}^{(i)}}(t)\bar{\hat{{\mathbf{x}}}}_s(t|t-1)$ holds for the sequential fusion framework, it follows that
\begin{align*}
\hat{\mathbf{y}}^{(i|i-1)}(t|t)
&=\boldsymbol{\Pi}^{\boldsymbol{\theta}^{(i)}}(t)\hat{\bar{\mathbf{x}}}^{(i-1)}(t|t)+\boldsymbol{\Pi}^{\boldsymbol{\zeta}^{(i)}}(t)\hat{\bar{\boldsymbol{\upsilon}}}^{(i|i-1)}(t|t)+\boldsymbol{\Pi}^{\boldsymbol{\gamma}^{(i)}}(t)\bar{\boldsymbol{\Pi}}^{\boldsymbol{\lambda}^{(i)}}(t)\bar{\hat{{\mathbf{x}}}}_s(t|t-1),\\
\hat{\mathbf{y}}^{(i|i-1)}(1|1)
  &=\boldsymbol{\Pi}^{\boldsymbol{\lambda}^{(i)}}(1)\hat{\bar{\mathbf{x}}}^{(i-1)}(1|1)+\hat{{\boldsymbol{\upsilon}}}^{(i|i-1)}(1|1),
\end{align*}
where for $l< i$
\begin{equation*}
\hat{\bar{\boldsymbol{\upsilon}}}^{(i|l)}(t|t)=\E[\bar{\boldsymbol{\upsilon}}^{(i)}|\mathbf{Y}_{l}(t)]=\hat{\bar{\boldsymbol{\upsilon}}}^{(i|l-1)}(t|t)+\bar{\mathcal{V}}^{(i,l)}(t)\boldsymbol{\Omega}^{(l)^{-1}}(t)\boldsymbol{\epsilon}^{(l)}(t),
\end{equation*}
with $\hat{\bar{\boldsymbol{\upsilon}}}^{(i|0)}(t|t)=\mathbf{0}_{4n\times 1}$ and its error, defined as $\tilde{\bar{\boldsymbol{\upsilon}}}^{(i|l)}(t|t)=\bar{\boldsymbol{\upsilon}}^{(i)}(t)-\hat{\bar{\boldsymbol{\upsilon}}}^{(i|l)}(t|t)$, is calculated as
\begin{equation}\label{tilde v proof}
\tilde{\bar{\boldsymbol{\upsilon}}}^{(i|l)}(t|t)=\tilde{\bar{\boldsymbol{\upsilon}}}^{(i|l-1)}(t|t)-\bar{\mathcal{V}}^{(i,l)}(t)\boldsymbol{\Omega}^{(l)^{-1}}(t)\boldsymbol{\epsilon}^{(l)}(t),
\end{equation}
where $\bar{\mathcal{V}}^{(i,l)}(t)=\boldsymbol{\Gamma}_{\bar{\boldsymbol{\upsilon}}^{(i)}\boldsymbol{\epsilon}^{(l)}}^{\beta}(t)$.
Under first-order properness conditions, \eqref{sequential mu}, \eqref{sequential mu3} and \eqref{pred upsilon} are obtained.

In addition, the innovations can be expressed in the following equivalent way
\begin{align}\label{sequential mu proof}
\boldsymbol{\epsilon}^{(i)}(t)&=\Delta\mathcal{D}^{\boldsymbol{\theta}^{(i)}}(t)\bar{\mathbf{x}}(t)+\Delta\mathcal{D}^{\boldsymbol{\zeta}^{(i)}}(t)\bar{\boldsymbol{\upsilon}}^{(i)}(t)+\mathcal{D}^{\boldsymbol{\chi}^{(i)}}(t)\bar{\boldsymbol{\xi}}^{(i)}(t)+\Delta\mathcal{D}^{\boldsymbol{\gamma}^{(i)}}(t)\bar{\boldsymbol{\Pi}}^{\boldsymbol{\lambda}^{(i)}}(t)\bar{\hat{{\mathbf{x}}}}_s(t|t-1)\nonumber\\&+\boldsymbol{\Pi}^{\boldsymbol{\theta}^{(i)}}(t)\tilde{\bar{\mathbf{x}}}^{(i-1)}(t|t)-\boldsymbol{\Pi}^{\boldsymbol{\zeta}^{(i)}}(t)\tilde{\bar{\boldsymbol{\upsilon}}}^{(i|i-1)}(t|t),\\
\label{sequential mu1 proof}\boldsymbol{\epsilon}^{(i)}(1)&=\Delta\mathcal{D}^{\boldsymbol{\lambda}^{(i)}}(1)\bar{\mathbf{x}}(1)+\boldsymbol{\Pi}^{\boldsymbol{\lambda}^{(i)}}(1)\tilde{\bar{\mathbf{x}}}^{(i-1)}(1|1)+\tilde{\bar{\boldsymbol{\upsilon}}}^{(i|i-1)}(1|1).
\end{align}
Hence, from \eqref{sequential mu proof} and \eqref{sequential mu1 proof}, $\bar{\mathcal{V}}^{(i,l)}(t)$ is given, for $l< i$, by:
\begin{align*}
\bar{\mathcal{V}}^{(i,l)}(t)&=\bar{\mathcal{F}}^{(i,l-1)}(t)\boldsymbol{\Pi}^{{\boldsymbol{\theta}^{(l)}}^{\texttt{T}}}(t)+\bar{\mathcal{G}}^{(i,l|l-1)}(t)\boldsymbol{\Pi}^{\boldsymbol{\zeta}^{{(l)}^{\texttt{T}}}}(t),\\
\bar{\mathcal{V}}^{(i,l)}(1)&=\bar{\mathcal{F}}^{(i,l-1)}(1)\boldsymbol{\Pi}^{{\boldsymbol{\lambda}^{(l)}}^{\texttt{T}}}(1)+\bar{\mathcal{G}}^{(i,l|l-1)}(1).
\end{align*}
where $\bar{\mathcal{F}}^{(i,l)}(t)=\boldsymbol{\Gamma}_{\bar{\boldsymbol{\upsilon}}^{(i)}\tilde{\bar{\mathbf{x}}}^{(l)}}^{\beta}(t,t|t)$ and $\bar{\mathcal{G}}^{(i,l+1|l)}(t)=\boldsymbol{\Gamma}_{\bar{\boldsymbol{\upsilon}}^{(i)}\tilde{\bar{\boldsymbol{\upsilon}}}^{(l+1|l)}}^{\beta}(t,t|t)$ are computed from \eqref{error x proof} and \eqref{tilde v proof} as follows: 
\begin{align*}
\bar{\mathcal{F}}^{(i,l)}(t)&=\bar{\mathcal{F}}^{(i,l-1)}(t)-\bar{\mathcal{V}}^{(i,l)}(t)\boldsymbol{\Omega}^{(l)^{-1}}(t)\bar{\boldsymbol{\Theta}}^{(l)^{\texttt{H}_{\rho}}}(t),\\
\bar{\mathcal{G}}^{(i,l+1|l)}(t)&=\bar{\mathcal{G}}^{(i,l+1|l-1)}(t)-\bar{\mathcal{V}}^{(i,l)}(t)\boldsymbol{\Omega}^{(l)^{-1}}(t)\bar{\mathcal{V}}^{{(l+1,l)}^{\texttt{H}_{\rho}}}(t)
\end{align*}
with $\bar{\mathcal{F}}^{(i,0)}(t)=\bar{\mathbf{T}}^{(i)^{\texttt{H}_{\rho}}}(t-1)$ and $\bar{\mathcal{G}}^{(i,l|0)}(t)=\mathbf{R}(t)\delta_{i,l}$. 
By applying the first-order propernes conditions yields \eqref{ve}, \eqref{ve1}, \eqref{vx} and \eqref{vtildev}.

Moreover, from \eqref{sequential mu proof} and \eqref{sequential mu1 proof}, the matrix $\bar{\boldsymbol{\Theta}}^{(i)}(t)$ is given by
\begin{align*}
\bar{\boldsymbol{\Theta}}^{(i)}(t)&=\bar{\mathbf{P}}^{(i-1)}(t|t)\boldsymbol{\Pi}^{\boldsymbol{\theta}^{(i)^{\texttt{T}}}}(t)+\boldsymbol{\Gamma}_{\bar{\mathbf{x}}\tilde{\bar{\boldsymbol{\upsilon}}}^{(i|i-1)}}^{\beta}(t,t|t)\boldsymbol{\Pi}^{\boldsymbol{\zeta}^{{(i)}^{\texttt{T}}}}(t),\\
\bar{\boldsymbol{\Theta}}^{(i)}(1)&=\bar{\mathbf{P}}^{(i-1)}(1|1)\boldsymbol{\Pi}^{1-\boldsymbol{\lambda}^{(i)^{\texttt{T}}}}(1)+\boldsymbol{\Gamma}_{\bar{\mathbf{x}}\tilde{\bar{\boldsymbol{\upsilon}}}^{(i|i-1)}}^{\beta}(1,1|1).
\end{align*}
where $\bar{\mathbf{P}}^{(i-1)}(t|t)=\boldsymbol{\Gamma}_{\tilde{\bar{\mathbf{x}}}^{(i-1)}}(t|t)$ and $\boldsymbol{\Gamma}_{\bar{\mathbf{x}}\tilde{\bar{\boldsymbol{\upsilon}}}^{(i|i-1)}}^{\beta}(t,t|t)=\boldsymbol{\Gamma}_{\bar{\boldsymbol{\upsilon}}^{(i)}\tilde{\bar{\mathbf{x}}}^{(i-1)}}^{\beta^{\texttt{H}_{\rho}}}(t,t|t)=\bar{\mathcal{F}}^{{(i,i-1)}^{\texttt{H}_{\rho}}}(t)$ since $\hat{\mathbf{x}}^{(i-1)}(t|t)\perp\tilde{\bar{\boldsymbol{\upsilon}}}^{(i|i-1)}(t|t)$ and $\tilde{\mathbf{x}}^{(i-1)}(t|t)\perp\hat{\bar{\boldsymbol{\upsilon}}}^{(i|i-1)}(t|t)$. Assuming first-order properness conditions, \eqref{sequential theta1} and \eqref{sequential theta3} are derived.

Meanwhile, the matrix $\boldsymbol{\Omega}^{(i)}(t)$ is of the form
\begin{align*}
\boldsymbol{\Omega}^{(i)}(t)&= \E\left[\Delta{\mathcal{D}}^{\boldsymbol{\theta}^{(i)}}(t)\bar{\mathbf{x}}(t)\bar{\mathbf{x}}^{\texttt{H}_{\rho}}(t)\Delta{\mathcal{D}}^{\boldsymbol{\theta}^{(i)^{{\texttt{H}}_{\rho}}}}(t)\right]\nonumber\\&+\E\left[\Delta{\mathcal{D}}^{\boldsymbol{\theta}^{(i)}}(t)\bar{\mathbf{x}}(t)\bar{\hat{\mathbf{x}}}_s^{{\texttt{H}_{\rho}}}(t|t-1)\bar{\boldsymbol{\Pi}}^{\boldsymbol{\lambda}^{(i)}}(t)\Delta{\mathcal{D}}^{\boldsymbol{\gamma}^{(i)^{\texttt{H}_{\rho}}}}(t)\right]\nonumber\\&+\E\left[\Delta{\mathcal{D}}^{\boldsymbol{\theta}^{(i)}}(t)\bar{\mathbf{x}}(t)\bar{{\boldsymbol{\upsilon}}}^{(i)^{\texttt{H}_{\rho}}}(t)\Delta{\mathcal{D}}^{\boldsymbol{\zeta}^{(i)^{\texttt{H}_{\rho}}}}(t)\right]+\E\left[\Delta{\mathcal{D}}^{\boldsymbol{\zeta}^{(i)}}(t)\bar{\boldsymbol{\upsilon}}^{(i)}(t)\bar{\mathbf{x}}^{\texttt{H}_{\rho}}(t)\Delta{\mathcal{D}}^{\boldsymbol{\theta}^{(i)^{{\texttt{H}}_{\rho}}}}(t)\right]\nonumber\\&+\E\left[\Delta{\mathcal{D}}^{\boldsymbol{\zeta}^{(i)}}(t)\bar{\boldsymbol{\upsilon}}^{(i)}(t)\bar{{\boldsymbol{\upsilon}}}^{(i)^{\texttt{H}_{\rho}}}(t)\Delta{\mathcal{D}}^{\boldsymbol{\zeta}^{(i)^{\texttt{H}_{\rho}}}}(t)\right]+\E\left[{\mathcal{D}}^{\boldsymbol{\chi}^{(i)}}(t)\bar{\boldsymbol{\xi}}^{(i)}(t)\bar{{\boldsymbol{\xi}}}^{(i)^{\texttt{H}_{\rho}}}(t){\mathcal{D}}^{\boldsymbol{\chi}^{(i)^{\texttt{H}_{\rho}}}}(t)\right]\nonumber\\&+\E\left[\Delta{\mathcal{D}}^{\boldsymbol{\gamma}^{(i)}}(t)\bar{\boldsymbol{\Pi}}^{\boldsymbol{\lambda}^{(i)}}(t)\bar{\hat{\mathbf{x}}}_s(t|t-1)\bar{\mathbf{x}}^{\texttt{H}_{\rho}}(t)\Delta{\mathcal{D}}^{\boldsymbol{\theta}^{(i)^{{\texttt{H}}_{\rho}}}}(t)\right]\nonumber\\&
+\E\left[\Delta{\mathcal{D}}^{\boldsymbol{\gamma}^{(i)}}(t)\bar{\boldsymbol{\Pi}}^{\boldsymbol{\lambda}^{(i)}}(t)\bar{\hat{\mathbf{x}}}_s(t|t-1)\bar{\hat{\mathbf{x}}}_s^{{\texttt{H}_{\rho}}}(t|t-1)\bar{\boldsymbol{\Pi}}^{\boldsymbol{\lambda}^{(i)}}(t)\Delta{\mathcal{D}}^{\boldsymbol{\gamma}^{(i)^{\texttt{H}_{\rho}}}}(t)\right]\nonumber\\&+{\boldsymbol{\Pi}}^{\boldsymbol{\theta}^{(i)}}(t)\bar{\mathbf{P}}^{(i-1)}(t|t){\boldsymbol{\Pi}}^{\boldsymbol{\theta}^{(i)}}(t)+\boldsymbol{\Pi}^{\boldsymbol{\theta}^{(i)}}(t)\bar{\mathcal{F}}^{{(i,i-1)}^{\texttt{H}_{\rho}}}(t)\boldsymbol{\Pi}^{\boldsymbol{\zeta}^{(i)^{\texttt{T}}}}(t)\nonumber\\&+\boldsymbol{\Pi}^{\boldsymbol{\zeta}^{(i)}}(t)\bar{\mathcal{F}}^{(i,i-1)}(t)\boldsymbol{\Pi}^{\boldsymbol{\theta}^{(i)^{\texttt{T}}}}(t)+\boldsymbol{\Pi}^{\boldsymbol{\zeta}^{(i)}}(t)\bar{\mathcal{G}}^{(i,i|i-1)}(t)\boldsymbol{\Pi}^{\boldsymbol{\zeta}^{(i)^{\texttt{T}}}}(t),\\
\boldsymbol{\Omega}^{(i)}(1)&= \E\left[\Delta{\mathcal{D}}^{\boldsymbol{\lambda}^{(i)}}(1)\bar{\mathbf{x}}(1)\bar{\mathbf{x}}^{\texttt{H}_{\rho}}(1)\Delta{\mathcal{D}}^{\boldsymbol{\lambda}^{(i)^{{\texttt{H}}_{\rho}}}}(1)\right]+{\boldsymbol{\Pi}}^{\boldsymbol{\lambda}^{(i)}}(1)\bar{\mathbf{P}}^{(i-1)}(1|1){\boldsymbol{\Pi}}^{\boldsymbol{\lambda}^{(i)^{\texttt{T}}}}(1)\nonumber\\&+{\boldsymbol{\Pi}}^{\boldsymbol{\lambda}^{(i)}}(1)\bar{\mathcal{F}}^{{(i,i-1)}^{\texttt{H}_{\rho}}}(1)+\bar{\mathcal{F}}^{(i,i-1)}(1){\boldsymbol{\Pi}}^{\boldsymbol{\lambda}^{(i)^{\texttt{T}}}}(1)+\bar{\mathcal{G}}^{(i,i|i-1)}(1).
\end{align*}
where $\bar{\mathcal{G}}^{(i,i|i-1)}(t)=\boldsymbol{\Gamma}_{\bar{\boldsymbol{\upsilon}}^{(i)}\tilde{\bar{\boldsymbol{\upsilon}}}^{(i|i-1)}}^{\beta}(t,t|t)=\boldsymbol{\Gamma}_{\tilde{\bar{\boldsymbol{\upsilon}}}^{(i|i-1)}}^{\beta}(t)$.
Thus, using the Hadamard product properties and under first-order properness conditions, \eqref{sequential omega1} and \eqref{sequential omega3} yield.

Subsequently, from \eqref{error x proof}, the filtering error {\it pseudo} covariance matrices satisfy the following equation
\begin{equation*}
\bar{\mathbf{P}}^{(i)}(t|t)=\bar{\mathbf{P}}^{(i-1)}(t|t)-\bar{\boldsymbol{\Theta}}^{(i)}(t)\boldsymbol{\Omega}^{(i)^{-1}}(t)\bar{\boldsymbol{\Theta}}^{(i)^{{\texttt{H}}_{\rho}}}(t)
\end{equation*}
where $\bar{\mathbf{P}}_s(t|t)=\bar{\mathbf{P}}^{(N)}(t|t)$ and $\bar{\mathbf{P}}^{(0)}(t|t)=\bar{\mathbf{P}}_s(t|t-1)$. By applying first-order properness conditions, \eqref{sequential P filter} is obtained.

Besides, note that $\hat{\bar{\mathbf{x}}}^{(0)}(t|t)=\hat{\bar{\mathbf{x}}}_s(t|t-1)$, the sequential predictor $\hat{\bar{\mathbf{x}}}_s(t+1|t)=\E[\bar{\mathbf{x}}(t+1)|\mathbf{Y}(t)]$ is given by:
\begin{equation}\label{predictoraugseq}
\hat{\bar{\mathbf{x}}}_s(t+1|t)=\bar{\boldsymbol{\Phi}}(t)\hat{\bar{\mathbf{x}}}_s(t|t)+\hat{\bar{\boldsymbol{\omega}}}_s(t|t)
\end{equation}
where $\hat{\bar{\boldsymbol{\omega}}}_s(t|t)=\hat{\bar{\boldsymbol{\omega}}}^{(N)}(t|t)$ is obtained from
\begin{equation*}
\hat{\bar{\boldsymbol{\omega}}}^{(i)}(t|t)=\hat{\bar{\boldsymbol{\omega}}}^{(i-1)}(t|t)+\bar{\mathcal{W}}^{(i)}(t)\boldsymbol{\Omega}^{(i)^{-1}}(t)\boldsymbol{\epsilon}^{(i)}(t),
\end{equation*}
 and the signal noise error, defined as $\tilde{\bar{\boldsymbol{\omega}}}^{(i)}(t|t)=\bar{\boldsymbol{\omega}}(t)-\hat{\bar{\boldsymbol{\omega}}}^{(i)}(t|t)$, is given by
\begin{equation*}\label{tilde w proof}
\tilde{\bar{\boldsymbol{\omega}}}^{(i)}(t|t)=\tilde{\bar{\boldsymbol{\omega}}}^{(i-1)}(t|t)-\bar{\mathcal{W}}^{(i)}(t)\boldsymbol{\Omega}^{(i)^{-1}}(t)\boldsymbol{\epsilon}^{(i)}(t).
\end{equation*}
with $\bar{\mathcal{W}}^{(i)}(t)=\boldsymbol{\Gamma}_{\bar{\boldsymbol{\omega}}\boldsymbol{\epsilon}^{(i)}}^{\beta}(t)$.
Under first-order properness conditions, \eqref{sequential predictor} and \eqref{pred w} hold.

The predictor errors, defined as $\tilde{\bar{\mathbf{x}}}_s(t+1|t)=\bar{\mathbf{x}}(t)-\hat{\bar{\mathbf{x}}}_s(t+1|t)$, are obtained from \eqref{predictoraugseq} as follows:
\begin{equation*}
\tilde{\bar{\mathbf{x}}}_s(t+1|t)
=\bar{\boldsymbol{\Phi}}(t)\tilde{\bar{\mathbf{x}}}_s(t|t)+\tilde{\bar{\boldsymbol{\omega}}}_s(t|t)
\end{equation*}

Therefore, from \eqref{sequential mu proof} and \eqref{sequential mu1 proof},  $\bar{\mathcal{W}}^{(i)}(t)$ is computed recursively as follows:
\begin{align*}
\bar{\mathcal{W}}^{(i)}(t)&=\bar{\mathcal{H}}^{(i-1)}(t)\boldsymbol{\Pi}^{\boldsymbol{\theta}^{(i)^{\texttt{T}}}}(t)+\bar{\mathcal{J}}^{(i|i-1)}(t)\boldsymbol{\Pi}^{\boldsymbol{\zeta}^{(i)^{\texttt{T}}}}(t)\\
\bar{\mathcal{W}}^{(i)}(1)&=\bar{\mathcal{H}}^{(i-1)}(1)\boldsymbol{\Pi}^{\boldsymbol{\lambda}^{(i)^{\texttt{T}}}}(1)+\bar{\mathcal{J}}^{(i|i-1)}(1)
\end{align*}
where $\bar{\mathcal{H}}^{(i)}(t)=\boldsymbol{\Gamma}_{\bar{\boldsymbol{\omega}}\tilde{\bar{\mathbf{x}}}^{(i)}}^{\beta}(t,t|t)$ and $\bar{\mathcal{J}}^{(i+1|i)}(t)=\boldsymbol{\Gamma}_{\bar{\boldsymbol{\omega}}\tilde{\bar{\boldsymbol{\upsilon}}}^{(i+1|i)}}^{\beta}(t,t|t)$ are calculated from \eqref{error x proof} and \eqref{tilde v proof} as follows:
\begin{align*}
\bar{\mathcal{H}}^{(i)}(t)&=\bar{\mathcal{H}}^{(i-1)}(t)\boldsymbol{\Pi}^{\boldsymbol{\theta}^{(i)^{\texttt{T}}}}(t)-\bar{\mathcal{W}}^{(i)}(t)\boldsymbol{\Omega}^{(i)^{-1}}(t)\bar{\boldsymbol{\Theta}}^{(i)^{\texttt{H}_{\rho}}}(t),\\
\bar{\mathcal{J}}^{(i+1|i)}(t)&=\bar{\mathcal{J}}^{(i+1|i-1)}(t)-\bar{\mathcal{W}}^{(i)}(t)\boldsymbol{\Omega}^{(i)^{-1}}(t)\bar{\mathcal{V}}^{{(i+1,i)}^{\texttt{H}_{\rho}}}(t),
\end{align*}
with $\bar{\mathcal{H}}^{(0)}(t)=\mathbf{0}_{4n\times 4n}$ and $\bar{\mathcal{J}}^{(i|0)}(t)=\bar{\mathbf{S}}^{(i)}(t)$.
By applying first-order properness conditions, \eqref{we}, \eqref{we1}, \eqref{wx} and \eqref{wtildev} are derived.

Finally, the prediction error {\it pseudo} covariance matrices $\bar{\mathbf{P}}_s(t+1|t)=\boldsymbol{\Gamma}_{\tilde{\bar{\mathbf{x}}}_s}^{\beta}(t+1|t)$ are computed as follows:
\begin{equation*}
\bar{\mathbf{P}}_s(t+1|t)=\bar{\boldsymbol{\Phi}}(t)\bar{\mathbf{P}}_s(t|t)\bar{\boldsymbol{\Phi}}^{\texttt{H}_{\rho}}(t)+\bar{\boldsymbol{\Phi}}(t)\bar{\mathcal{H}}_s^{\texttt{H}_{\rho}}(t)+\bar{\mathcal{H}}_s(t)\bar{\boldsymbol{\Phi}}^{\texttt{H}_{\rho}}(t)+\boldsymbol{\Gamma}_{\tilde{\bar{\boldsymbol{\omega}}}_s}^{\beta}(t|t)
\end{equation*}
where $\bar{\mathcal{H}}_s(t)=\boldsymbol{\Gamma}_{\bar{\boldsymbol{\omega}}\tilde{\bar{\mathbf{x}}}_s}^{\beta}(t,t|t)=\bar{\mathcal{H}}^{(N)}(t)$, $\bar{\mathcal{K}}_s(t)=\boldsymbol{\Gamma}_{\tilde{\bar{\boldsymbol{\omega}}}_s}^{\beta}(t|t)=\boldsymbol{\Gamma}_{\tilde{\bar{\boldsymbol{\omega}}}^{(N)}}^{\beta}(t|t)=\bar{\mathcal{K}}^{(N)}(t)$ is obtained from
\begin{equation*}
\bar{\mathcal{K}}^{(i)}(t)=\bar{\mathcal{K}}^{(i-1)}(t)-\bar{\mathcal{W}}^{(i)}(t)\boldsymbol{\Omega}^{(i)^{-1}}(t)\bar{\mathcal{W}}^{{(i)}^{\texttt{H}_{\rho}}}(t).
\end{equation*}
with $\bar{\mathcal{K}}^{(0)}(t)=\bar{\mathbf{Q}}(t)$.
Assuming first-order properness conditions, \eqref{sequential P predictor} and \eqref{tildew} are derived.

\end{document}